\RequirePackage{fix-cm}
\documentclass[smallextended,envcountreset]{svjour3}
\smartqed

\usepackage[round]{natbib}
\setcitestyle{aysep={},yysep={;}} 

\usepackage{hyperref}
\hypersetup{
unicode      = {false},
pdftoolbar   = {true},
pdfmenubar   = {true},
pdffitwindow = {true},
pdftitle     = {amon},
pdfauthor    = {Biner et al.},
pdfsubject   = {amon},
pdfkeywords  = {amon},
pdfnewwindow = {true},
colorlinks   = {true},
linkcolor    = {blue},
citecolor    = {blue},
filecolor    = {black},
urlcolor     = {blue},
breaklinks   = {true}
}

\usepackage{amsmath}
\usepackage{amssymb}
\usepackage{pifont}
\usepackage{multirow}
\usepackage{multicol}
\usepackage{epsfig}
\usepackage{soul}
\usepackage{colortbl}
\usepackage{curves}
\usepackage{epic}
\usepackage{pgf}
\usepackage{array}
\usepackage{xspace}
\usepackage{float}
\usepackage{cases}
\usepackage{silence}
\usepackage{subcaption,graphicx}
\usepackage{booktabs}
\usepackage{tabularx}
\usepackage{standalone}
\usepackage{pgfplots}

\pgfplotsset{compat=1.18}

\usepackage{fancyvrb}
\DefineVerbatimEnvironment{MyVerbatim}{Verbatim}
{commandchars=\\\{\}, formatcom=\color{black}}

\def\R{{\mathbb{R}}}
\def\N{{\mathbb{N}}}
\def\E{{\mathbb{E}}}

\newcommand{\nomad}{{\sf NOMAD}\xspace}
\newcommand{\mads}{{MADS}\xspace}
\newcommand{\pywake}{{\tt PyWake}\xspace}
\newcommand{\amon}[1]{${\sf amon #1}$\xspace} 

\newcommand{\p}{\mathbf p}
\newcommand{\x}{\mathbf x}
\newcommand{\y}{\mathbf y}
\renewcommand{\u}{\mathbf u}
\newcommand{\X}{\mathcal X}

\newcommand{\T}{\mathcal T}
\newcommand{\abs}[1]{\left\lvert #1\right\rvert}

\definecolor{Red}{rgb}{1,0,0}
\definecolor{Green}{rgb}{0,.6,0}
\definecolor{Blue}{rgb}{0,0,1}
\definecolor{Pink}{rgb}{0.7,0,0.7}

\usepackage{tikz}
\usetikzlibrary{fit}
\usetikzlibrary{positioning}
\usetikzlibrary{shapes,arrows}
\tikzstyle{block} = [rectangle, draw, fill=blue!20, text centered, rounded corners, minimum height=2em]
\tikzstyle{inputblock} = [rectangle, draw, fill=green!30, text centered, rounded corners, minimum height=2em]
\tikzstyle{outputblock} = [rectangle, draw, fill=red!30, text centered, rounded corners, minimum height=2em]
\tikzstyle{line} = [draw, -latex']

\usepackage[nameinlink,capitalise,noabbrev]{cleveref}
\crefformat{equation}{#2(#1)#3}

\journalname{Optimization and Engineering}

\title{\amon{}: A wind farm simulator for blackbox optimization benchmarking}
\titlerunning{\amon{}: A wind farm simulator for blackbox optimization benchmarking}

\author{L\'eon~Biner \and
Jos\'ephine~Gobert \and
Merlin~Keller \and
S\'ebastien~{Le~Digabel} \and
Antoine~Lesage-Landry \and
Julien~Pelamatti}

\authorrunning{L. Biner et al.}

\begin{document}

\institute{L. Biner \at
GERAD and Polytechnique Montr\'eal, Montr\'eal, QC, Canada \\
\email{leon.biner@etud.polymtl.ca} \\
ORCID: 0009-0003-8479-2155
\and
J. Gobert \at
GERAD and Polytechnique Montr\'eal, Montr\'eal, QC, Canada \\
\email{josephine.gobert@etud.polymtl.ca}
\and
M. Keller \at
EDF R\&D, Chatou, France \\
\email{merlin.keller@edf.fr} 
\and
S. {Le~Digabel} (corresponding author) \at
GERAD and Polytechnique Montr\'eal, Montr\'eal, QC, Canada \\
\email{sebastien.le-digabel@polymtl.ca} \\
ORCID: 0000-0003-3148-5090
\and
A. Lesage-Landry \at
GERAD and Polytechnique Montr\'eal, Montr\'eal, QC, Canada \\
\email{antoine.lesage-landry@polymtl.ca} \\
ORCID: 0000-0001-9652-6557
\and
J. Pelamatti \at
EDF R\&D, Chatou, France \\
\email{julien.pelamatti@edf.fr} \\
ORCID: 0000-0002-1769-2715
}

\maketitle

\begin{abstract}
This work presents \amon{}, a suite of nine instances of a wind farm layout optimization problem for benchmarking blackbox optimization solvers. The development of \amon{} is motivated by a lack of realistic problems in the blackbox optimization community, making it a valuable tool for algorithm development. Instances offer different settings, objectives, constraints, and optimization variables. \amon{} also includes biobjective, constraint-free and variable-dimension instances. It is further customizable and instances can be readily created or modified. Objectives are stochastic, but a seed can be provided to make them deterministic. They also offer a variable fidelity level. The wind farm model takes into account the interactions between wind and turbines, especially the wake effect through the \pywake library and the topography of the wind farm, but also the probability of failure and cost of replacement of each turbine's main component. The \amon{} suite provides realistic blackbox optimization problems in the form of an open-source code. Extensive considerations have been given to reproducibility across platforms, and we provide several preliminary solutions to each instance.
\end{abstract}

\section{Introduction}

\begin{figure}[htbp]
\centering
\hspace{-1.5cm}
\begin{tikzpicture}[node distance=2cm, auto]
\node [block] (problem) {Optimization problem};
\node [block, below of=problem] (solver) {Solver};

\path [line] (solver.east) -- ++(2,0) -- ++(0,2)  node[pos=0.5, right] {$\x_1, \x_2, \ldots, \x_N$}-- (problem.east);
\path [line] (problem.west) -- ++(-0.8,0) -- node[pos=0.5,left] {$f(\x_1), f(\x_2), \ldots, f(\x_N)$} ++(0,-2) --  (solver.west);
\end{tikzpicture}
\caption{Blackbox optimization process}
\label{diag:bbo_process}
\end{figure}
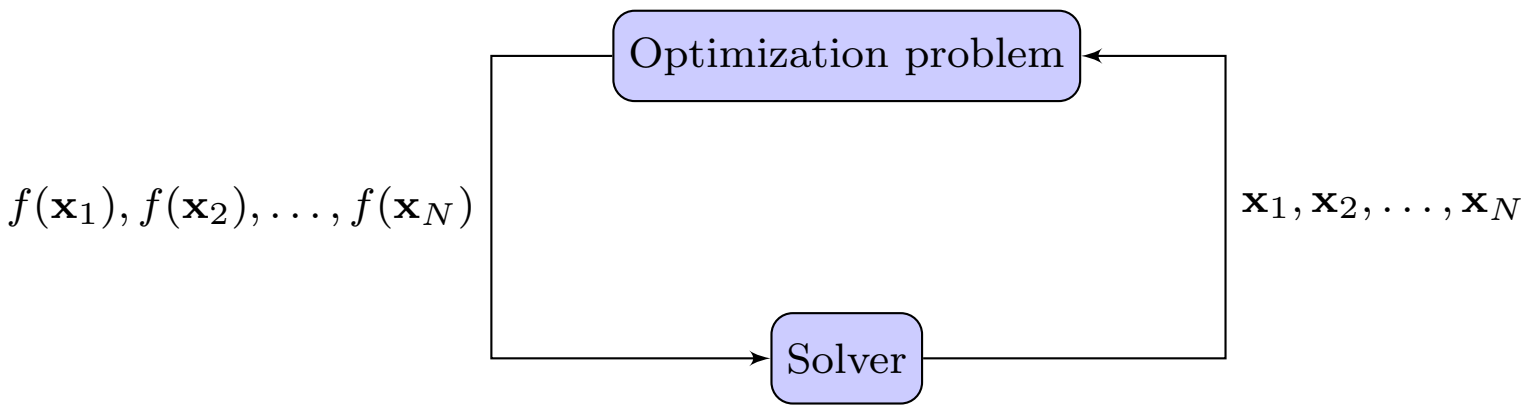

Blackbox optimization (BBO) considers problems of the form:
\begin{equation}
\min_{\x \in \Omega} \; f(\x),
\label{eq:BBO_problem_def}
\end{equation}
where $f: \X \subseteq \R^n \to \R$ is the objective function and $\Omega \subseteq \X$ is the set of feasible points. In BBO, the function $f$ is assumed to be unknown and only accessible through point-wise evaluations, i.e., given a query point $\x \in \X$, we obtain the scalar value $f(\x)$, but no additional information such as gradients or other analytic structure. Evaluations of $f$ are typically expensive or time-consuming, which often makes the number of queries the main performance measure. Algorithms designed to solve~\eqref{eq:BBO_problem_def} must select the next evaluation point based only on past queries and their outputs in order to identify a solution of high quality within a limited evaluation budget. The BBO process is illustrated in \cref{diag:bbo_process}.

As in standard mathematical optimization, BBO problems can be classified into several families, depending on the properties of the objective function, constraints, and decision variables. The main categories are described below. Unconstrained problems assume that the feasible set of points coincides with the entire search space, i.e., $\Omega = \X$. The problem then becomes
$$\min_{\x \in \X} f(\x).$$

Constrained problems include restrictions on the search space, often defined by constraint functions $c_j:\X \to \R$.
Problem~\eqref{eq:BBO_problem_def} is then formulated as
$$\min_{\x \in \Omega} \; f(\x), \text{ with }
\Omega = \{\x \in \X : c_j(\x) \leq 0, j = 1, 2, \ldots, m\}$$
where $m$ is the number of constraints.
Equivalently, one writes
\begin{align*}
&\min_{\x \in \X} f(\x), \\
&\text{s.t.} \quad  c_j(\x) \leq 0, \quad j = 1, 2, \ldots, m.
\end{align*}
We refer the readers to \citet{AuHa2026} for a treatment of constrained BBO.

Problems can also be deterministic or stochastic. In deterministic problems like the aforementioned ones, each query returns a fixed scalar value for the objective function and the constraints, meaning that evaluating the same point twice will result in the same output. In stochastic BBO problems, function and constraint evaluations may be noisy. The problem is then reformulated, for example, as
\begin{align*}
&\min_{\x \in \X} \E_{\Theta_0} [f(\x, \Theta_0)],\\
&\text{s.t.} \quad \E_{\Theta_j}[c_j(\x, \Theta_j)] \leq 0, \quad j = 1,2, \ldots, m,
\end{align*}
where $\Theta_j$ denotes a random variable for all $j \in \{0, 1, \ldots, m\}$.
Other risk measures can be used instead of expectation, such as the optimized certainty equivalent~\citep{BeTe2007,hu2025} and the conditional value-at-risk~\citep{RoUr2002}.
More information on stochastic optimization can be found in \citet{AuBiCoKo2023,DzKoLed2020,spall2003introduction}.

The domain of the objective function and its constraints may contain variables that are continuous, discrete, categorical, or a combination of those. BBO with categorical variables is explored in \citet{catmads}. The domain can also feature meta or hierarchical variables, as well as a variable dimension, significantly impacting complexity~\citep{G-2022-11}.

Lastly, problems can also have one or several objectives. Single-objective problems seek to optimize a scalar function $f(\x)$ like the above ones, whereas multi-objective problems involve a vector objective function. As in \citet{DmultiMADSsearchstrategies}, a multi-objective problem may be described as
$$\min_{\x \in \X} f(\x) = (f_1(\x), f_2(\x), \ldots, f_q(\x)),$$
where $q \geq 2$ is the number of objectives.
Because the objectives are often conflicting, a single input value rarely minimizes all of them simultaneously. In this case, a compromise between them must be sought.

Some blackboxes offer approximations that sacrifice accuracy for faster evaluations.
These problems offer a fidelity parameter~\citep{PeWiGu2018}, which indicates how accurate an objective function or constraint result is.
Single-fidelity optimization does not take advantage of the lower fidelities, while multi-fidelity optimization leverages cheaper approximations alongside expensive high-fidelity evaluations to improve efficiency~\citep{AlAuDiLedLe23}.
The example of a stochastic function where fidelity controls the number of Monte-Carlo draws is given in \citet{AlAuDiLedLe26}.
A low number of draws implies a noisy function, while a higher number implies a more precise evaluation.

Having established the formal setting of BBO, we now turn to how these methods are used in practice and how they are evaluated.
BBO problems are often complex, and therefore computationally expensive to solve.
New solvers need to be benchmarked on test problems, usually computer simulations, before they can be deployed in real use cases~\citep{Beiranvand2017,MoWi2009}.
BBO has found many applications in complex engineering problems~\citep{AlAuGhKoLed2020}, and as such engineering problems are particularly well suited for benchmarking BBO solvers. 

Such benchmarking suites have already been developed, though they remain scarce.
For example, \texttt{solar}~\citep{solar_paper} provides ten instances consisting of design aspects for a concentrated solar power plant.
Variables can be continuous, discrete, or categorical.
Some instances also feature stochastic outputs, multi-fidelity, and multiple objectives.
However, every instance has a fixed dimension, so there are no meta or hierarchical variables.
Moreover, there is at most one categorical variable, and the dimension never exceeds $29$.
Another example is \texttt{Micro-PRIAD}~\citep{micropriad}, which provides ten instances of an asset management problem on electric power grids.
It also features discrete and continuous variables, stochastic outputs, and multi-fidelity.
Two aspects make this problem unique.
It features intermediate outputs, meaning that solvers get information at three moments during an evaluation and can abort it earlier if unsuccessful.
It also features sub-sampling, where the cheaper stochastic part of the blackbox can be isolated from the more expensive deterministic part, allowing fast repeated evaluations of the stochastic part, which significantly reduces execution time.
However, there are no categorical, meta, or hierarchical variables, and the dimension is limited to $28$.
Neither \texttt{solar} nor \texttt{Micro-PRIAD} provides the option of creating custom instances or modifying existing ones.
Cat-Suite~\citep{catsuite} gathers mixed-variable problems with categorical variables.
For wind farm layout optimization specifically, test cases have been proposed by the IEA Wind Task~37~\citep{BaSt2019,wes-8-865-2023}, by the GECCO wind farm layout optimization competition~\citep{WiRo2018}, and in the EXPObench library~\citep{BlGu2023}. However, these are not versatile benchmarking suites featuring multiple problems for a variety of solvers, and are more focused on the application itself.

This paper presents \amon{}, a collection of nine instances of a wind farm layout optimization problem.
Developed in the same mindset as the aforementioned benchmarking suites, it offers features filling the mentioned gaps.
On top of discrete, continuous and categorical variables, it also features meta and hierarchical variables, making the dimension of some instances variable.
Categorical variables are also more numerous, ranging from a few to tens of them.
It further features stochastic outputs, multi-fidelity, multi-objective instances, and a constraint-free option.
Moreover, \amon{} is fully customizable, meaning that users can modify or create instances at will.
With an easy installation process, the versatility of this package and its ease of use make it a valuable tool for benchmarking any blackbox optimization solver.
Great care is given to reproducibility across platforms, as the implementation relies solely on NumPy version~2.5.1~\citep{numpy_paper}, all dependencies are frozen to exact versions, and stochastic outputs can be made reproducible through a user-defined random seed. Reference solutions obtained with NOMAD, PRIMA, CMA-ES and NSGA-II are provided for each proposed instance.

The remaining sections of this manuscript are as follows.
First, background and literature review on wind farm modelling is provided in \cref{section:lit_review}, followed by a detailed presentation of the \amon{} package in \cref{section:amon_program}.
Tests and results are discussed in \cref{section:tests}.
Finally, technical details about the usage of \amon{} and its instances are described in \cref{section:instances,app:param_files,app:wind_data,app:commands}.

\section{Wind farms}
\label{section:lit_review}

Wind is one of the most promising renewable sources of energy, driving significant research in wind farm development~\citep{VeDy2019}. Wind turbines are almost always located next to other wind turbines to reduce costs~\citep{PaJo2009}, forming a wind farm.

\subsection{Onshore and offshore}

A wind farm can be constructed on land (onshore), or at sea (offshore). Both present distinct engineering challenges and operate under fundamentally different conditions~\citep{Bilgili2011905}. Onshore wind farms benefit from easier access for construction, maintenance, and grid connection, and generally involve lower installation costs.
However, they are subject to greater land-use constraints and visual impact~\citep{Bilgili2011905}, and to complex terrain effects that create turbulent, heterogeneous wind conditions~\citep{emeis2012}.
Offshore wind farms, by contrast, experience stronger and more consistent winds, with less turbulence due to the absence of surface roughness from vegetation and topography. They also avoid many of the land-use conflicts that constrain onshore development.
The trade-off lies in the substantially higher costs of offshore foundations and installation~\citep{Bilgili2011905}, whose logistics are complex in a marine environment~\citep{vis201680}.

From an optimization standpoint, the two settings give rise to different wind turbine placement problems.
Offshore layouts are often designed on relatively flat, homogeneous terrain (or water), allowing simplified wake and wind resource models, whereas onshore optimization must contend with complex topography, spatially varying roughness, and stricter constraints on turbine placement.
This work focuses on onshore wind farm layout optimization, though a substantial body of research addresses the offshore setting as well~\citep{FiPi2019,OffshoreWindFarms2026}.
The challenges specific to offshore wind farms, such as the complex installation process~\citep{AmFiPaRo24}, have also been investigated from an optimization standpoint, including in industry~\citep{FiKrHjMoPi2020}.

\subsection{Wind turbine operation}

\begin{figure}[htbp]
\centering
\begin{tikzpicture}

\begin{axis}[
    xlabel={Wind speed [m/s]},
    ylabel={Power [MW]},
    xmin=3, xmax=28,
    ymin=0, ymax=2.5,
    axis y line*=left,
    axis x line*=bottom,
    grid=both,
    label style={font=\small},
    xtick distance=2
]
\addplot[blue, thick, mark=*, mark size=1.5pt] coordinates {
    (3,0.0) (4,0.0666) (5,0.154) (6,0.282) (7,0.46) (8,0.696)
    (9,0.996) (10,1.341) (11,1.661) (12,1.866) (13,1.958) (14,1.988)
    (15,1.997) (16,1.999) (17,2.0) (18,2.0) (19,2.0) (20,2.0)
    (21,2.0) (22,2.0) (23,2.0) (24,2.0) (24.99, 2.0) (25,0.0) (26,0.0) (27,0.0) (28,0.0)
};
\end{axis}

\end{tikzpicture}
\caption{Example of a wind turbine power curve}
\label{fig:v80-powercurve-article}
\end{figure}
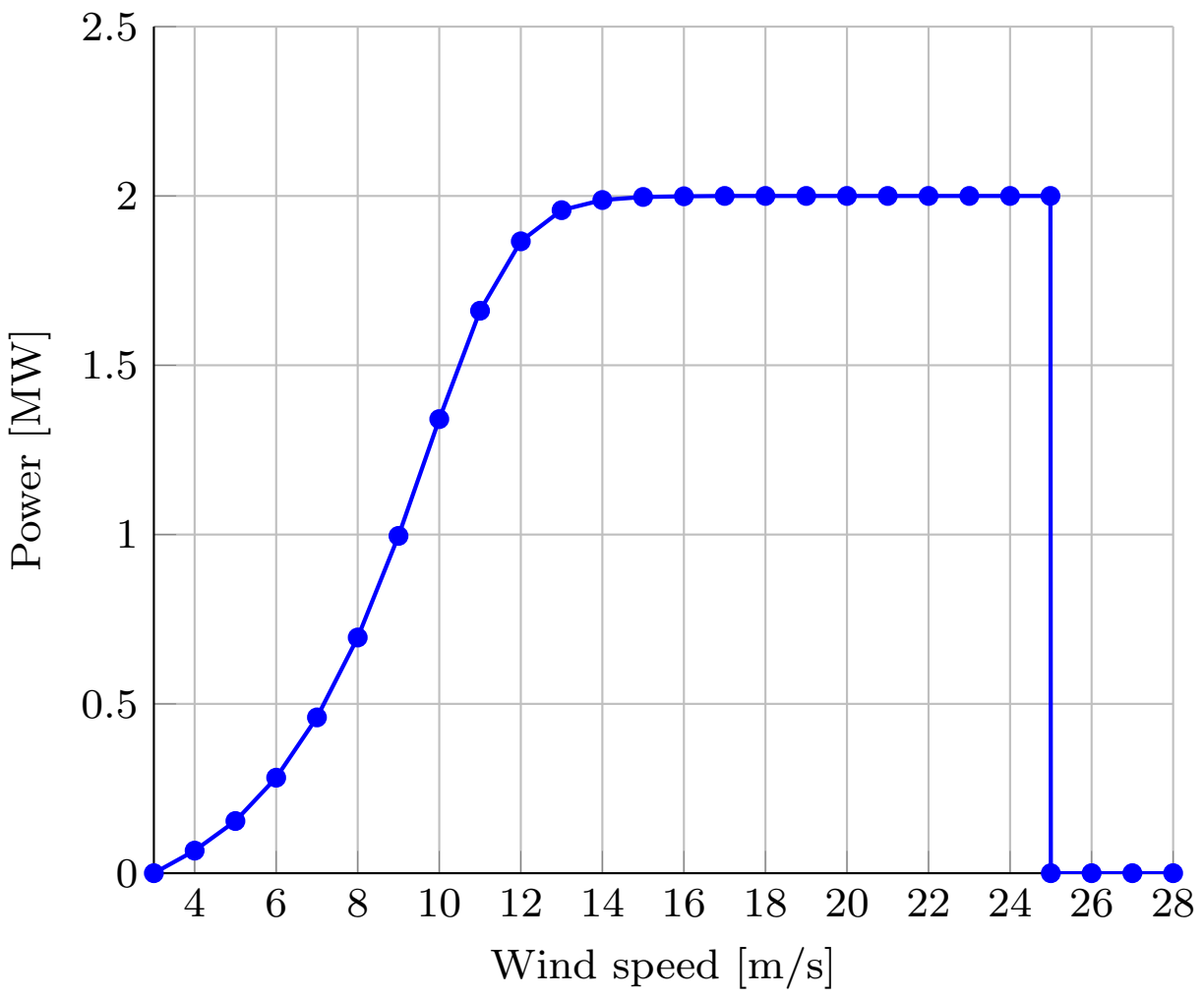

A wind turbine converts the kinetic energy of moving air into electrical energy through a sequence of energy transformations~\citep{manwell2002wind}.
The wind flowing over the rotor blades generates lift, causing the rotor to spin.
This rotational energy is transferred to a generator, which produces electricity.
The fraction of the kinetic energy of the wind that is extracted by a turbine is called the power coefficient, denoted $C_\text{p}$.
Its theoretical maximum is given by the Betz limit, equal to $16/27 \approx 59.3\%$.
The power output of a wind turbine is governed by
$$P = \frac{1}{2} \rho A U^3 C_\text{p},$$
where $\rho$ is the air density, $A$ is the rotor swept area, and $U$ is the wind speed~\citep{kalmikov2017wind}.
Turbines operate within a range of wind speeds, where power output varies.
For a specific turbine, this operation range is determined by its power curve, which plots the power generated at different wind speeds.
An example of such a curve is shown in \cref{fig:v80-powercurve-article}.

\subsection{Turbine-flow interactions}

An important phenomenon to consider when designing a wind farm is the wake effect~\citep{ShHa2016}. As a turbine extracts energy from the wind, it produces a downstream region of reduced wind speed and increased turbulence, known as the wake. Turbines positioned in the wake of another turbine have less kinetic energy to extract from the wind, and therefore produce less electric power~\citep{GONZALEZLONGATT2012329}. Typically, the reduction of wind speed and the turbulence are calculated separately. We split them into a wake deficit and a wake turbulence effect.

Oftentimes, a turbine will lie in the wakes of several upstream turbines simultaneously, meaning the multiple wakes must be combined into a single effective wake. This is called wake superposition~\citep{ZoPoAg20}. This is a non-trivial calculation, because wake interactions are non-linear~\citep{2016JPhCS.749a2003G}, and simple computations have empirically shown limited accuracy~\citep{Li2023}. The choice of a model for superposing wakes can have a great effect on the power generated by a wind farm~\citep{ZoPoAg20}.

Due to the variation of wind speed at different altitudes, the wind speed through a turbine swept area is not uniform, and the large size of turbine blades makes this effect non-negligible~\citep{MuLu2020}.
Calculations therefore rely on a scalar wind speed representing the whole swept area, such as the rotor equivalent wind speed~\citep{WaCa2014}.
In this work, this scalar value is referred to as the rotor average wind speed.

\begin{figure}[htbp]
\centering
\includegraphics[width=0.7\linewidth]{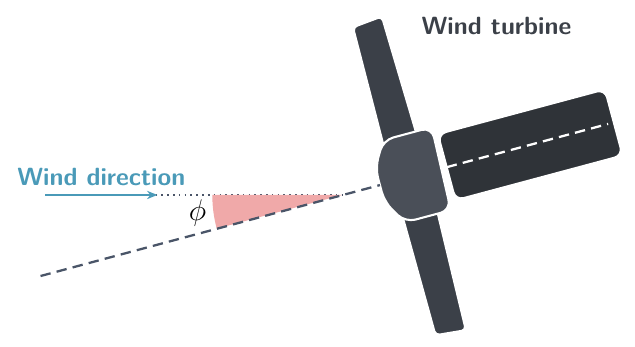}
\caption{Example of yaw misalignment}
\label{fig:yaw_misalignment}
\end{figure}

While the wake effect is purely downstream, a turbine also perturbs the upstream wind flow, though to a much lesser extent. This effect is called the blockage deficit~\citep{medici2011blockage}. As an obstacle, the turbine increases pressure in front of it, decelerating the wind~\citep{medici2011blockage}. When calculating the wake, it is assumed that the wind flow is perpendicular to the turbine swept area. However, in some situations~\citep{kragh2014yawmisuse}, a yaw misalignment as illustrated by the angle $\phi$ in \cref{fig:yaw_misalignment} is desirable, and can even be used as a strategy when optimizing the production of a wind farm~\citep{Michael2019wakesteering}.
When such a situation occurs, the extracted wind speed has a lateral component, causing the wake to deflect sideways from the turbine centreline~\citep{jimenez2009deflection}.
This effect is called wake deflection.

\subsection{Wind farm modelling}

By modelling the effects of wind turbines on the surrounding wind field, the influence of turbine placement on the local wind conditions can be quantified. 
These modified wind conditions can then be combined with the power characteristics of the turbines to compute the electrical power production of the wind farm.

In this section, the wake deficit, wake turbulence effect, superposition, rotor average, blockage deficit, and wake deflection models used by \amon{} to accurately represent a wind farm are presented.
\amon{} offers multiple levels of fidelity (see \cref{section:amon_program}), and therefore uses different models depending on the fidelity level.
These models are implemented using the Python library \pywake~\citep{pywake}, whose documentation describes them in detail.

Several wake deficit models exist, with varying complexity and accuracy~\citep{CrHe1999}.
The Reynolds-averaged Navier--Stokes (RANS) and large eddy simulation (LES) models are precise, but require extensive computing time~\citep{PoBa2020}.
Because the goal of \amon{} is to provide a realistic benchmarking problem, and not an engineering decision-making tool, these models are not used. Instead, \amon{} uses the Jensen model~\citep{Jensen83}, which is the simplest and fastest wake deficit model but also the least accurate, the Gaussian model of \citet{bastankhah2014wakemodel}, which is more precise but also slower, and a variant of \citet{bastankhah2014wakemodel} in which the initial wake width depends on the turbulence intensity.

For wake superposition, only two models are used: the largest deficit method, i.e., if two wakes overlap, the wake at the intersection is simply the larger of the two individual wakes, and the root-sum-squared method~\citep{VoWi2020}, i.e., the wake at any point is given by the square root of the quadratic sum of the individual wakes covering this point.

For the rotor average models, which average the wind speed over the swept rotor area, \amon{} uses the rotor centre model, which simply considers the wind speed at the centre of the rotor, and circular Gauss integration models, which use multiple points across the swept area to calculate the average.
For the blockage effect, \amon{} uses the Rathmann model~\citep{MeRa2021}, which is an approximation of the vortex cylinder model of \citet{BrGa2015}.
Finally, the models of \citet{jimenez2009deflection,crespo1996turbulence} are used for wake deflection and wake turbulence, respectively.

\subsection{Wind farm layout optimization}

In its simplest form, the wind farm layout optimization problem consists of determining the placement of a given number of turbines within a delimited domain to maximize their total annual energy production.
Other objectives, such as minimizing the land area or the variability of the power produced by the turbines, can be considered simultaneously, leading to multi-objective optimization problems~\citep{MultiObjWFO2026}.
This problem is challenging, as it can involve hundreds of design variables and thousands of constraints~\citep{StNi2019}. A comparison of eight optimization methods on a realistic instance confirms these difficulties and shows that derivative-free methods perform as well as gradient-based ones~\citep{wes-8-865-2023}.

A wide range of strategies have been applied to this problem, such as genetic algorithms~\citep{MoPoDi94}, heuristic methods~\citep{AYTUNOZTURK2004179}, pattern search~\citep{DuCa2012}, and heuristics based on mixed-integer linear programming~\citep{FiMo2016}.
Additionally, more decisions, such as turbine yaw angles~\citep{FlNi2016}, heights~\citep{ChLi2013}, models~\citep{ChZh2013}, and cable routing~\citep{FiFi2023}, can be optimized, adding further complexity. Recently, alternative mathematical programming approaches have been explored to address the complexity of wake interactions. In particular, an endogenous wake model that incorporates wake propagation directly into a mixed-integer linear programming formulation has been proposed~\citep{FiFi2026}, and later used on GPUs to screen the moves of a local search whose accepted moves are confirmed with \pywake~\citep{FiFi2026b}.

\section[The amon suite]{The \amon{} suite}
\label{section:amon_program}

This section introduces the \amon{} suite and presents available objective functions, constraints, and optimization variables, how it makes its calculations, and how to use it.

\subsection{Introduction to the suite}

\amon{} is a command-line software package that simulates a wind farm layout optimization problem, offering several objective functions, constraints, optimization variables, and specific features.
It also provides nine pre-made instances, described in \cref{section:instances} and denoted \amon{1} to \amon{9}, along with the ability to specify custom instances. \amon{} features multiple commands, which can be used to run different parts of the package (see \cref{app:commands}). The wind farm simulation is launched with the \texttt{run} command, but other commands exist to visualize data such as geographical locations or wind turbine power curves, to show the details of a pre-made instance, or to start a local server. As inputs, the \texttt{run} command takes an instance number or a parameter file describing an instance, a point to evaluate, and optionally a fidelity value and a random seed. 

\begin{figure}[htbp]
\centering
\begin{tikzpicture}[node distance=2cm, auto]
\node [inputblock] (instance) {Instance};
\node [inputblock, below=0.3cm of instance] (point) {Point};
\node [inputblock, below=0.3cm of point] (fidelity) {Fidelity};
\node [inputblock, below=0.3cm of fidelity] (seed) {Seed};
\node [draw=none, fit=(instance)(seed)] (first_col) {};

\node [block, right=2cm of first_col] (amon) {\amon{}};

\node [draw=none, above=0.03cm of amon] (dummy_up) {};
\node [draw=none, below=0.03cm of amon] (dummy_down) {};

\node [outputblock, right=2cm of dummy_up] (objective) {Objective};
\node [outputblock, right=2cm of dummy_down] (constraints) {Constraints};

\path [line] (instance) -- (amon);
\path [line] (point) -- (amon);
\path [line] (fidelity) -- (amon);
\path [line] (seed) -- (amon);
\path [line] (amon) -- (constraints);
\path [line] (amon) -- (objective);
\end{tikzpicture}
\caption{High level view of the \amon{} package}
\label{diag:basic_flowchart}
\end{figure}
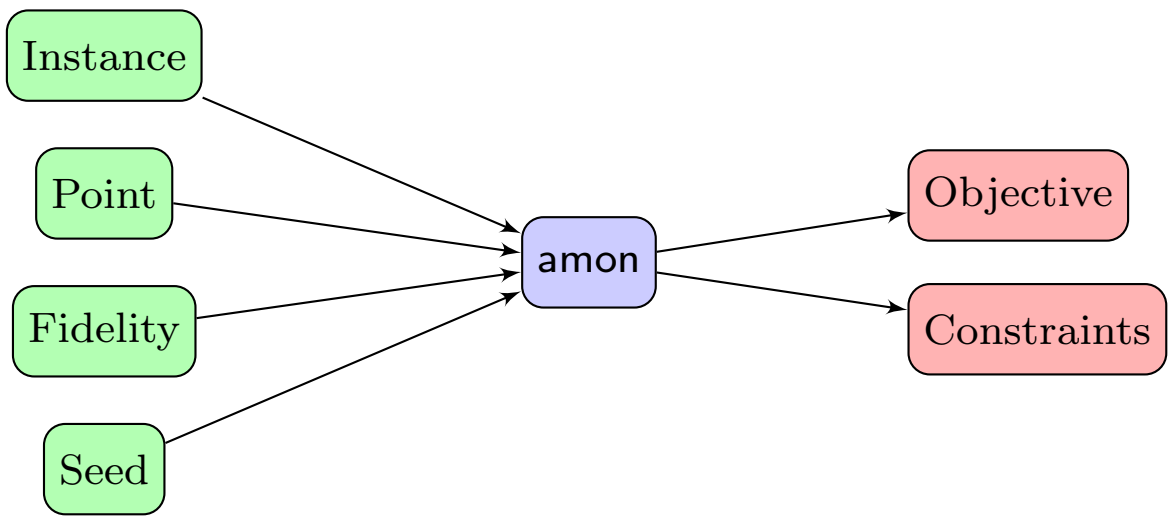

The instance number or parameter file provides context for the problem, i.e., the zone where the wind farm is located, the terrain elevation and the wind speed and direction data for that zone, the objective function, the constraints, the variables to optimize, the available turbine models and the number of turbines. The point to evaluate specifies the values of the optimization variables for every turbine, which are the position, model, height, and yaw angle. The fidelity value controls the accuracy of the calculations, and the random seed specifies the starting point of the pseudo-random number generator. A high level view of \amon{} is shown in \cref{diag:basic_flowchart}.

\subsection{Optimization variables}

The wind farm design problem consists of up to four variables for each turbine, where the number of turbines $k \in \N$ defines the problem dimension $n$, a multiple of $k$ (at most $5k$) that depends on which variables are optimized.
All variables are collected in $\x \in \R^n$, with
$\x^\top = [\x_1^\top~\x_2^\top~\cdots~\x_k^\top]$,
where $\x_i$ denotes the decision related to Turbine~$i$ with $i \in \{1, 2, \ldots, k\}$.

Let $\u_i \in \R^2$ be the two-dimensional continuous position variable of Turbine~$i$.
Then, define $t_i$ to be the categorical variable indicating the model of Turbine~$i$.
Several different models of wind turbines exist, each with its own characteristics.
Selecting the most appropriate model is, therefore, a primary concern.
Variable~$t_i$ is expressed in the form of an integer representing the index of the model such that $t_i \in \{0, 1, \ldots, N_\text{t} - 1\}$, where~$N_\text{t}$ is the number of available turbine models.
Next, let $h_i \geq 0$ be the continuous height variable of Turbine~$i$.
With the speed of wind increasing with height, modifying the height of a turbine has a direct effect on the electric power it can produce.
Finally, denote by $\phi_i\in [0, 2\pi)$ the continuous yaw misalignment angle variable of Turbine~$i$.
All variables related to Turbine~$i$ are then collected in $\x_i \in \R^{n/k}$, made of the optimized variables among $u_{i_1}$, $u_{i_2}$, $t_i$, $h_i$, and $\phi_i$.

\subsection{The cost over lifetime function}
\label{section:col}

The cost over lifetime (COL) function is central to \amon{}
and is used to calculate the return on investment and the levelized cost of electricity objectives as well as the budget constraint.
Consider a wind farm consisting of $k \in \N$ turbines, each turbine having $M \in \N$ components that can break, and $\X$ the domain of the objective function.
Define
\begin{align*}
\p &= (p_1, p_2, \ldots, p_k) \in \R^k_+ &&: \text{purchase price of each turbine;} \\
\boldsymbol{\lambda}  &= (\lambda_1, \lambda_2, \ldots, \lambda_k) \in \R^k_+ &&: \text{installation cost of each turbine;} \\
\mathbf{\tilde h} &= (\tilde h_1, \tilde h_2, \ldots, \tilde h_k) \in \R^k_+ &&: \text{added height of each turbine;} \\
\boldsymbol{\eta}  &= (\eta_1, \eta_2, \ldots, \eta_k) \in \R^k_+ &&: \text{cost per metre of added height;} \\
\mathbf{G} &= [g_{i,j}] \in \R^{k \times M}_+ &&: g_{i,j} \text{ is the cost of the $j^\text{th}$ component}\\
&&&\phantom{:}\text{ on the $i^\text{th}$ turbine; and} \\
\mathbf{R} &= [r_{i,j}] \in \N^{k \times M} &&: r_{i,j} \text{ is the number of replacements}\\
&&&\phantom{:}\text{ of the $j^\text{th}$ component of the $i^\text{th}$ turbine}\\
&&&\phantom{:}\text{ over the lifetime of the farm.}
\end{align*}
All of these parameters depend on the model and height of each turbine. Let $\text{COL}:\X \to \R_+$ be defined as
$$\text{COL}(\x) = \mathbf{1}^\top (\p + \boldsymbol{\lambda}) + \boldsymbol{\eta}^\top \mathbf{\tilde h} + \sum_{i=1}^{k} \sum_{j=1}^{M} g_{i,j} r_{i,j}.$$

In \amon{}, only the four most critical and failure-prone components of the wind turbine, viz., the rotor, main bearing, gearbox, and generator, are considered, and $M = 4$.

\subsection{Objectives}

The \amon{} package offers three objectives, presented below. The objectives used by an instance are specified in its parameter file.

 First, one may seek to maximize energy production. The annual energy production (AEP) determines the amount of energy produced in megawatt-hours (MWh) by the wind farm in one year. It is computed using functions from the \pywake library and requires the following information:
\begin{multicols}{2}
\begin{enumerate}
\item the model used to calculate wake interactions between turbines;
\item the models describing the effects of turbines on the wind field;
\item the convergence tolerance;
\item the interpolation method;
\item the precision of wind speed and direction data;
\item the wind data;
\item the coordinates of each turbine;
\item the height of each turbine;
\item the model of each turbine; and
\item the yaw misalignment of each turbine.
\end{enumerate}
\end{multicols} 
\noindent Items~1 to~5 are set according to the fidelity level, while Item~6 is provided by the instance number or parameter file.
Items~7 to~10 represent optimization variable $\x$. The actual calculation uses the \texttt{All2AllIterative} object from the \pywake library, and the details can be found in the \pywake documentation~\citep{pywake}.

\begin{figure}[htbp]
\centering

\begin{minipage}[b]{0.64\linewidth}
\centering

\resizebox{\linewidth}{!}{%
\begin{tikzpicture}[node distance=2cm, auto]
\node [inputblock] (point) {Point};
\node [inputblock, below=0.3cm of point] (instance) {Instance};
\node [inputblock, below=0.3cm of instance] (seed) {Seed};
\node [inputblock, below=0.3cm of seed] (fidelity) {Fidelity};
\node [draw=none, fit=(point)(instance)] (first_col_first_2) {};
\node [block, right=0.5cm of first_col_first_2] (terrain_elevation) {Terrain elevation};
\node [block, below=0.3cm of terrain_elevation] (env_setup) {Environmental setup};
\node [block, below=0.3cm of env_setup] (precision_selector) {Precision Selector};
\node [draw=none, fit=(env_setup)] (second_col) {};
\node [block, right=0.3cm of second_col] (py_wake) {\pywake};
\node [outputblock, right=0.3cm of py_wake] (aep) {AEP};

\path [line] (instance.east) -- (env_setup.north west);
\path [line] (seed.east) -- (env_setup.south west);
\path [line] (point.east) -- (terrain_elevation.west);
\path [line] (fidelity.east) -- (precision_selector.west);
\path [line] (env_setup.east) -- (py_wake.west);
\path [line] (terrain_elevation.east) -- (py_wake.north west);
\path [line] (precision_selector.east) -- (py_wake.south west);
\path [line] (py_wake) -- (aep);
\end{tikzpicture}%
}
\vspace{0.3cm}
(a)
\end{minipage}
\hfill
\begin{minipage}[b]{0.34\linewidth}
\centering

\resizebox{\linewidth}{!}{%
\begin{tikzpicture}
\node[inputblock] (point) {Point};
\node[inputblock, below=0.3cm of point] (L) {L};
\node[inputblock, below=0.3cm of L] (AEP) {AEP};
\node[inputblock, below=0.3cm of AEP] (S) {S};
\node [draw=none, fit=(point)(AEP)] (entre_point_aep){};
\node[block, right=1cm of point] (COL) {COL};
\node [draw=none, below=0.3cm of COL] (column_2_row_2) {};
\node[outputblock, right=1cm of COL] (LCOE) {LCOE};
\node[outputblock, below=0.3cm of LCOE] (ROI) {ROI};

\path [line] (point) -- (COL);
\path [line] (COL) -- (LCOE);
\path [line] (COL) -- (ROI);
\path [line] (L) -- (COL);
\path [line] (S) -- (ROI);
\path [line] (L) -- (LCOE);
\path [line] (L) -- (ROI);
\path [line] (AEP) -- (ROI);
\path [line] (AEP) -- (LCOE);
\end{tikzpicture}%
}
\vspace{0.3cm}
(b)
\end{minipage}

\caption{High level view of (a) AEP, (b) ROI and LCOE calculation process}
\label{diag:obj_flowchart}
\end{figure}
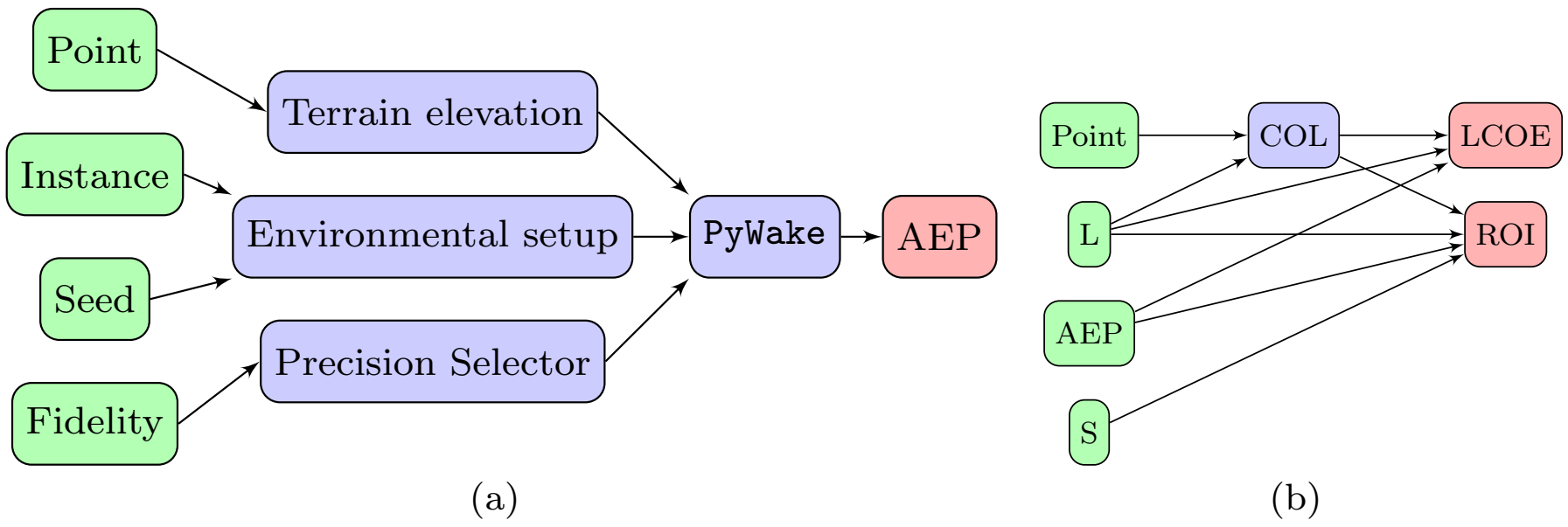

Next, one may pursue economic benefit. Denote the retail price of one megawatt-hour of energy by $s$ and the wind farm's lifetime in years by $\ell$. The return on investment function $\text{ROI}:\X \to \R$ is defined as $$\text{ROI}(\x) = \ell \times s \times \text{AEP}(\x) - \text{COL}(\x).$$

Finally, one may want to compare the cost of different means of electricity generation on a consistent basis. The levelized cost of electricity function $\text{LCOE}: \X \to \R$ is defined as
$$\text{LCOE}(\x) = \frac{\text{COL}(\x)}{\ell \times \text{AEP}(\x)},$$ and is independent of retail price. The objective functions' computation processes can be visualized in~\cref{diag:obj_flowchart}.

\subsection{Constraints}

Four constraints are offered by this blackbox, all of which are quantifiable and relaxable in the sense of \citet{LedWild2015}, and independent of fidelity. Three are deterministic and one is stochastic.

Consider first the placement constraint. Let $\T \subset \R^2$ be a compact polygonal region representing the terrain where the wind farm is to be built, and let $\u_1, \u_2, \ldots, \u_k \in \R^2$ be the positions of the $k$ turbines. We define the placing constraint $c_1: \X \to \R_+$, where $\X$ is the domain of the objective function, as
\begin{equation}
c_1(\x) = \sum_{i=1}^{k} \inf\{\|\u_i - \y\|_2 : \y \in \T\}.
\label{eq:c1}
\end{equation}
Hence, $c_1(\x) = 0$ if and only if all turbines are within the desired region. Otherwise, $c_1(\x) > 0$ and~\eqref{eq:c1} gives the sum of the distances between the turbines outside the wind farm's allocated region and its closest edge.

The second constraint imposes the minimum spacing between turbines. Let $\mathbf{d} = (d_1, d_2, \ldots, d_k)$ be the diameters of the $k$ turbines.
The spacing constraint $c_2:\X \to \R$ is defined by
$$c_2(\x) = -\frac{1}{2} 
\sum_{i=1}^{k} \sum_{\substack{j=1, \\ j \neq i}}^{k} 
\min\big\{\|\u_i - \u_j\|_2 - d_i - d_j, \; 0\big\}.$$
This constraint checks if the turbines are too close to each other. 
Specifically, each pair of turbines needs to have at least the sum of their diameters between them to be feasible.
If all of the turbines have a sufficient distance between them, the value of the constraint is zero.
If not, it is the sum, over all pairs of turbines that are too close, of the distance missing to reach the sum of their diameters.

The third constraint enforces a maximum spending budget. Let $c_3:\X \to \R$ be
$$c_3(\x) = \text{COL}(\x) - b,$$ where $b>0$ is the budget set by the user.

The last constraint limits the height of each turbine.
Let ${\mathbf h} = (h_1, h_2, \ldots, h_k)$ be the respective heights of the $k$ turbines and $\mathbf{m} = (m_1, m_2, \ldots, m_k)$ their maximum allowed heights. The height constraint $c_4:\X \to \R_+$ is defined by
$$c_4(\x) = \sum_{i = 1}^{k} \left( \max\left\{h_i - m_i, 0\right\} + \max\left\{\frac{d_i}{2} - h_i, 0\right\} \right).$$

For constraint-free benchmarking instances, \amon{} adapts the problem formulation and heavily penalizes infeasible queries, i.e., $\x \notin \Omega$, by augmenting the objective function. Let $(\gamma_1, \gamma_2, \gamma_3, \gamma_4) = (0.05, 0.1, 0.1, 0.01)$ be the penalization factors associated with constraints $(c_1, c_2, c_3, c_4)$. Considering the original objective function $f:\X \to \R$, define the penalized objective function $g:\X \to \R$ as $$g(\x) = f(\x) + \abs{f(\x)} \sum_{j = 1}^4 \gamma_j \max(c_j(\x), 0).$$

\subsection{Fidelity}

In \amon{}, different levels of fidelity can be set, as in other multi-fidelity frameworks for wind farm optimization~\citep{ReFuLaBuLaMa2014}. A higher fidelity is meant to be more accurate, but is more expensive in computing time. \amon{} defines six levels of fidelity, from~$0$ to~$5$, each with a different set of models (see \cref{section:lit_review}), convergence tolerance, number of bins for categorizing wind speed and direction data, and interpolation method.
\Cref{subsec:test/fidelity} illustrates the behaviour of the fidelity mechanics of \amon{}.

\subsection{Stochasticity aspects}

This section discusses the different sources of stochasticity present in \amon{}.

\amon{} approximates the distributions of wind speed and direction through the wind farm's terrain based on past observations.
To simulate the variation between yearly wind patterns, \amon{} adds Gaussian noise to the collected data, which results in modified distributions.
Let $v$ and $\theta$ be the wind velocity (in m/s) and orientation (in degrees) of an observation, and $V$ and $\Theta$ be the corresponding modified velocity and orientation to be used for the calculation. Then, for each observation,
\begin{align*}
V &\sim \text{N}(v, 1),\\
\Theta &\sim \text{N}(\theta, 14),
\end{align*}
where $\text{N}(\mu, \sigma^2)$ denotes a Gaussian random variable with expected value $\mu$ and variance $\sigma^2$. Units for $V$ and $\Theta$ are respectively in m/s and degrees. The chosen variances for wind speed and direction are not estimated from data, but are adapted from the values chosen in \citet{QuKiKiHaDy2020}.

The wind farm cost model can also be made stochastic. In the COL function definition (\cref{section:col}), the number of replacements $r_{i,j}$ of each part of the wind turbine is used. The lifetimes of the four main components of a wind turbine are modelled by the following Weibull distributions, with parameters taken from \citet{TiJi2011}:
\begin{align*}
\text{Rotor} &\sim \text{Wei}(10^{-6}, 3),\\
\text{Main bearing} &\sim \text{Wei}(6.4 \times 10^{-5}, 2),\\
\text{Gearbox} &\sim \text{Wei}(1.95 \times 10^{-6}, 3),\\
\text{Generator} &\sim \text{Wei}(8.26 \times 10^{-5}, 2),
\end{align*}
where the Weibull distribution Wei$(\alpha, \beta)$ is defined by the probability density function
$$f(t; \alpha, \beta) = \beta \alpha t^{\beta - 1}\mathrm{e}^{-\alpha t^\beta},$$
with $t \geq 0$, the time expressed in months.

To obtain the number of failures of each part, successive lifetimes are sampled independently from its distribution until their sum exceeds the lifetime of the wind farm. Therefore, the number of replacements for every part can vary from evaluation to evaluation.

\section{Computational tests}
\label{section:tests}

This section presents the tests made to characterize \amon{}. At the end of the section, optimization results obtained from several BBO solvers are presented.

\subsection{Server of evaluations}
\label{subsection:server-tests}
In order to save the execution time overhead caused by importing libraries, \amon{} provides a server of evaluations.
This server stays active and makes computations for the user, allowing users to request evaluations instead of launching the blackbox themselves every time.
\Cref{fig:exec_time} shows the difference in execution time between running \amon{4} at different fidelities without~(\cref{fig:exec_time_a}) and with~(\cref{fig:exec_time_b}) the server option enabled. The execution time is reduced by about $2.1$~seconds (on this specific computer) for every fidelity when using the server.
This feature provides execution speed comparable to an in-memory implementation, while allowing a simple and universal command-line workflow.

\subsection{Fidelity}   
\label{subsec:test/fidelity}
\begin{figure}[htbp]
  \centering
  \begin{subfigure}[b]{0.48\linewidth}
    \centering
    \begin{tikzpicture}
  \begin{axis}[
    ybar,
    width=8.5cm, height=6cm,
    bar width=0.6,
    ymin=0, ymax=4.1,
    ytick={0,0.5,1,1.5,2,2.5,3,3.5,4},
    yticklabels={0.0,0.5,1.0,1.5,2.0,2.5,3.0,3.5,4.0},
    xtick={0,1,2,3,4,5},
    xticklabels={0,1,2,3,4,5},
    enlarge x limits=0.1,
    xlabel={Fidelity},
    ylabel={Average execution time [s]},
    ymajorgrids, grid style={dotted, gray!40},
    axis line style={gray!70!black},
    nodes near coords,
    nodes near coords style={font=\scriptsize,
      /pgf/number format/.cd, fixed, precision=3},
    every axis plot/.append style={fill=blue, draw=none},
  ]
    \addplot coordinates {(0,2.561) (1,2.671) (2,2.791) (3,3.046) (4,3.417) (5,3.774)};
  \end{axis}
\end{tikzpicture}
    \caption{Nominal execution}
    \label{fig:exec_time_a}
  \end{subfigure}
  \hfill
  \begin{subfigure}[b]{0.48\linewidth}
    \centering
    \begin{tikzpicture}
  \begin{axis}[
    ybar,
    width=8.5cm, height=6cm,
    bar width=0.6,
    ymin=0, ymax=4.1,
    ytick={0,0.5,1,1.5,2,2.5,3,3.5,4},
    yticklabels={0.0,0.5,1.0,1.5,2.0,2.5,3.0,3.5,4.0},
    xtick={0,1,2,3,4,5},
    xticklabels={0,1,2,3,4,5},
    enlarge x limits=0.1,
    xlabel={Fidelity},
    ylabel={Average execution time [s]},
    ymajorgrids, grid style={dotted, gray!40},
    axis line style={gray!70!black},
    nodes near coords,
    nodes near coords style={font=\scriptsize,
      /pgf/number format/.cd, fixed, precision=3},
    every axis plot/.append style={fill=blue, draw=none},
  ]
    \addplot coordinates {(0,0.474) (1,0.53) (2,0.691) (3,0.89) (4,1.228) (5,1.651)};
  \end{axis}
\end{tikzpicture}
    \caption{With server of evaluations}
    \label{fig:exec_time_b}
  \end{subfigure}
  \caption{Average execution time versus fidelity without using the server of evaluations (a) and with (b)}
  \label{fig:exec_time}
\end{figure}
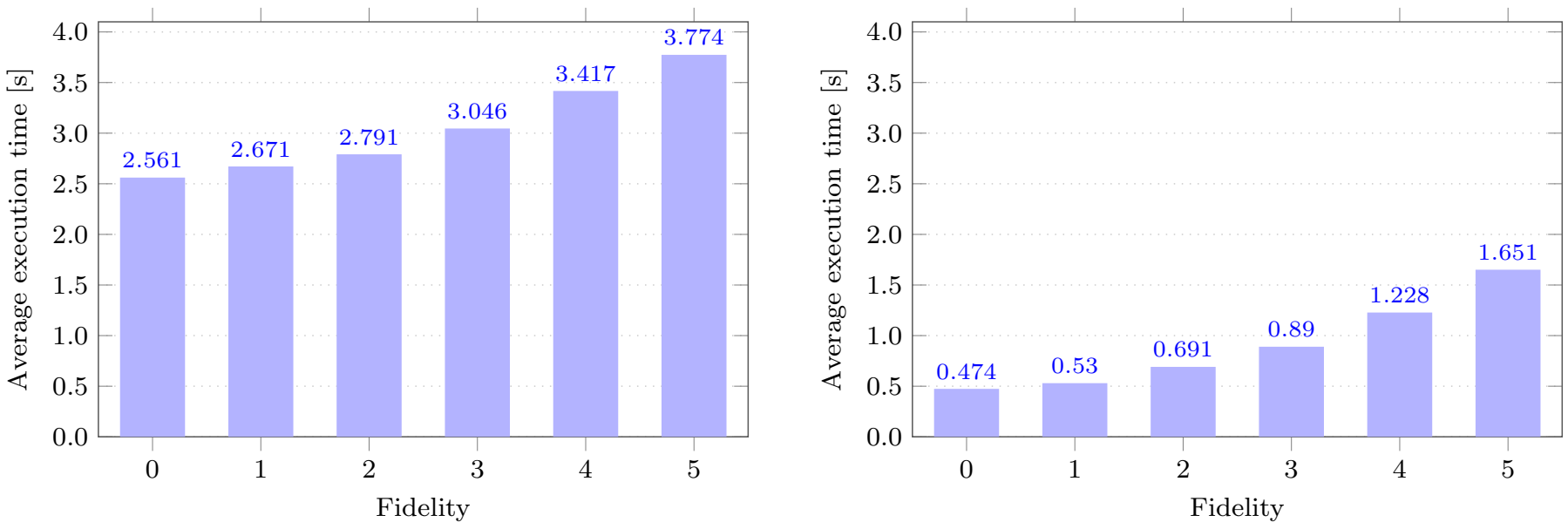

A fidelity system offers solvers control over computing time at the expense of precision.
As seen in \cref{fig:exec_time}, the computing time increases with fidelity, which is the expected behaviour. 

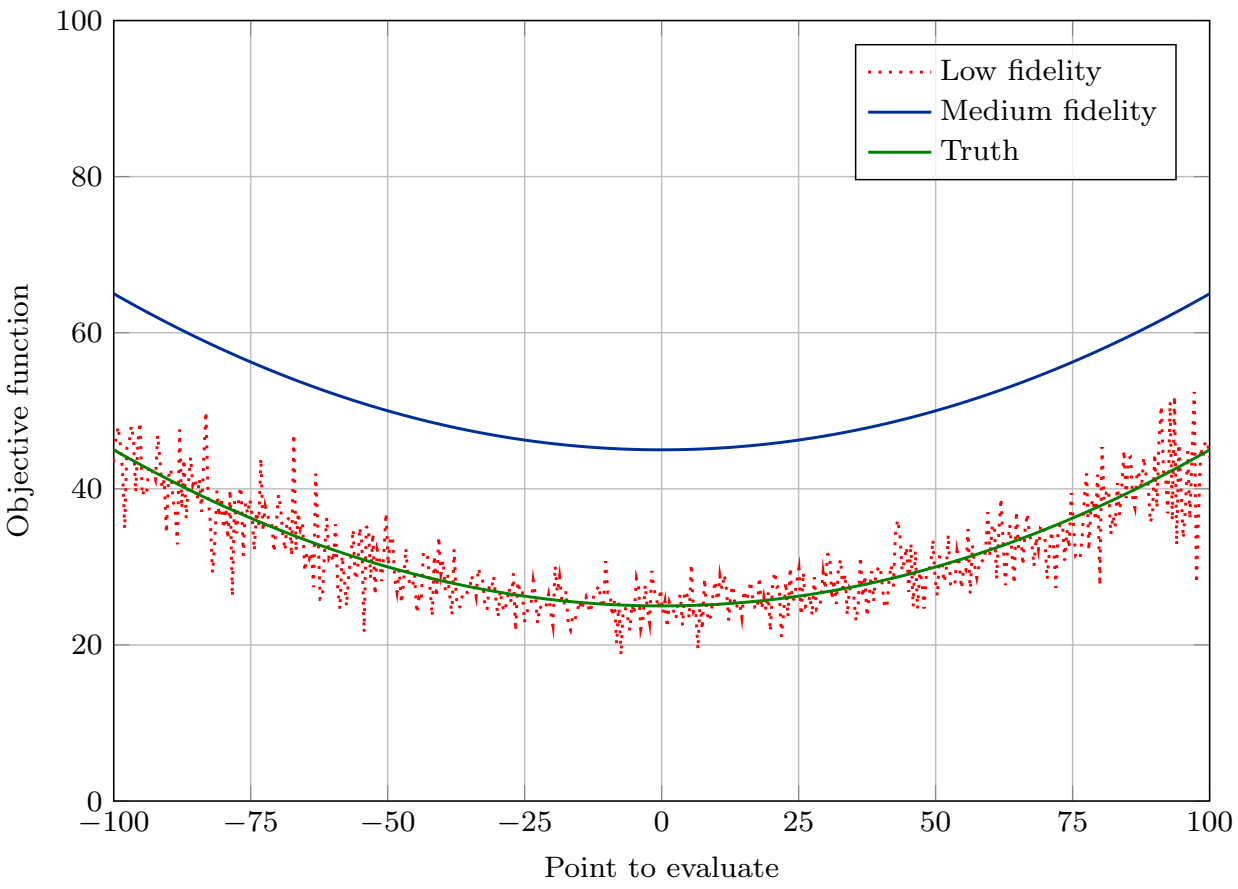
\begin{figure}[htbp]
\centering
\pgfmathsetseed{42}
\begin{tikzpicture}
\begin{axis}[
    width=12cm, height=9cm,
    xmin=-100, xmax=100,
    ymin=0, ymax=100,
    xtick={-100,-75,...,100},
    ytick={0,20,...,100},
    xlabel={Point to evaluate},
    ylabel={Objective function},
    grid=major,
    legend pos=north east,
    legend cell align=left,
    legend style={fill=white, fill opacity=0.8, draw opacity=1, text opacity=1},
    domain=-100:100,
    samples=500,
]

\addplot[red, dotted, thick] {
    (25 + 0.002*x^2)
    + 0.1*(25 + 0.002*x^2)*sqrt(-2*ln(1-rnd))*cos(360*rnd)
};
\addlegendentry{Low fidelity}

\addplot[blue!70!cyan!60!black, thick, samples=100] {45 + 0.002*x^2};
\addlegendentry{Medium fidelity}

\addplot[green!50!black, thick, samples=100] {25 + 0.002*x^2};
\addlegendentry{Truth}

\end{axis}
\end{tikzpicture}
\caption{Similar form versus similar function value}
\label{fig:form_vs_error}
\end{figure}

BBO algorithms want to use lower fidelities to quickly explore the search space and find the most promising direction. Therefore, similarity in the relation between points is more important than  absolute difference with the truth. To illustrate this, consider~\cref{fig:form_vs_error}. Observe that the blue curve captures the behaviour of the truth much better than the red curve, even though the red curve is closer in value. This makes the blue curve much more useful in finding quality directions in the search space.

To quantify this, the relationship between different points at different fidelities is compared. BBO algorithms explore the search space by ranking candidate points and following the best one. \Cref{fig:points_hierarchy} shows how similarly the different fidelities rank $100$~points according to their objective function value for the same instance. This similarity is computed as follows. Let $\tau_1$ and $\tau_2$ be two ordered sets of the same $n$ elements, where $\tau_1(i)$ denotes the rank of element~$i$ in $\tau_1$. Define the Kendall tau distance~\citep{kendall_distance} as
$$K_d(\tau_1, \tau_2) = \abs{\{(i, j) \in \{1, 2, \ldots, n\}^2 : \tau_1(i) < \tau_1(j),\; \tau_2(i) > \tau_2(j)\}}.$$ This distance counts the number of pairwise disagreements between two ordered sets. If the sets are identical, the distance is $0$.
If one set is the opposite of the other, meaning the order is as different as possible, the distance is $\binom{n}{2}$. In order to get a similarity value between $0$ and $1$, define the similarity function between two ordered sets of $n$ elements as
$$\zeta(\tau_1, \tau_2) = 1 - \dfrac{K_d(\tau_1, \tau_2)}{\binom{n}{2}},$$ which returns $1$ when the sets are identical and $0$ when they are opposed. In \cref{fig:points_hierarchy}, $100$~different points are evaluated on the same instance at every fidelity, generating one ordered set of $100$~elements for each fidelity.
The similarity function $\zeta$ has been evaluated between each set and the set obtained with the highest fidelity.

\begin{figure}[htbp]
\centering
\begin{tikzpicture}
\begin{axis}[
    ybar,
    bar width=0.8,
    width=10cm,
    height=7.5cm,
    xmin=-0.5, xmax=5.5,
    ymin=0, ymax=1.9,
    xtick={0,1,2,3,4,5},
    ytick={0,0.25,0.5,0.75,1.0,1.25,1.5,1.75},
    yticklabel style={/pgf/number format/fixed,
                      /pgf/number format/precision=2,
                      /pgf/number format/fixed zerofill},
    xlabel={Fidelity},
    ylabel={Error [\%]},
    ymajorgrids=true,
    grid style={dashed, gray!25},
    axis line style={black},
    tick align=outside,
    axis on top=false,
]
\addplot[fill=blue, draw=none] coordinates {
    (0, 0.127993)
    (1, 1.814696)
    (2, 0.367253)
    (3, 0.689683)
    (4, 0.076823)
    (5, 0.000000)
};
\end{axis}
\end{tikzpicture}
\caption{Error with increasing fidelity on a custom instance of \amon{}}
\label{fig:error_fidelity}
\end{figure}
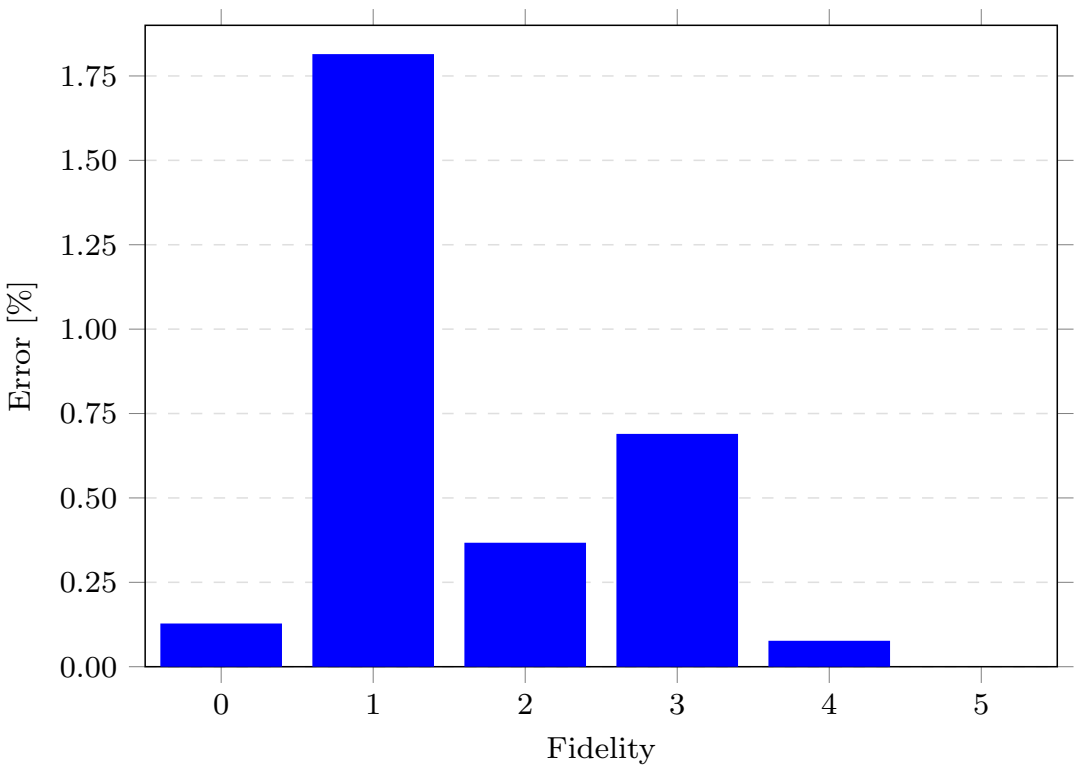

\Cref{fig:error_fidelity} shows the average relative error on the objective function, with respect to the highest fidelity, for different points evaluated on a custom instance of \amon{}. Notice that higher fidelity does not always imply closer results in value.

\begin{figure}[htbp]
\centering
\begin{tikzpicture}
\begin{axis}[
    width=10cm,
    height=7.5cm,
    xlabel={Fidelity},
    ylabel={Similarity},
    xmin=0, xmax=5,
    ymin=0.9615, ymax=1,
    xtick={0,1,2,3,4,5},
    ytick={0.965,0.970,0.975,0.980,0.985,0.990,0.995,1.000},
    yticklabel style={/pgf/number format/fixed,
                      /pgf/number format/precision=3,
                      /pgf/number format/fixed zerofill},
    grid=both,
    minor tick num=0,
    grid style={gray!60},
    axis line style={black},
    tick align=outside,
]
\addplot[const plot, very thick, blue] coordinates {
    (0, 0.9628282828282828)
    (1, 0.9763636363636363)
    (2, 0.983030303030303)
    (3, 0.9882828282828283)
    (4, 0.9963636363636363)
    (5, 1.0)
};
\end{axis}
\end{tikzpicture}
\caption{Similarity of the hierarchy of points}
\label{fig:points_hierarchy}
\end{figure}
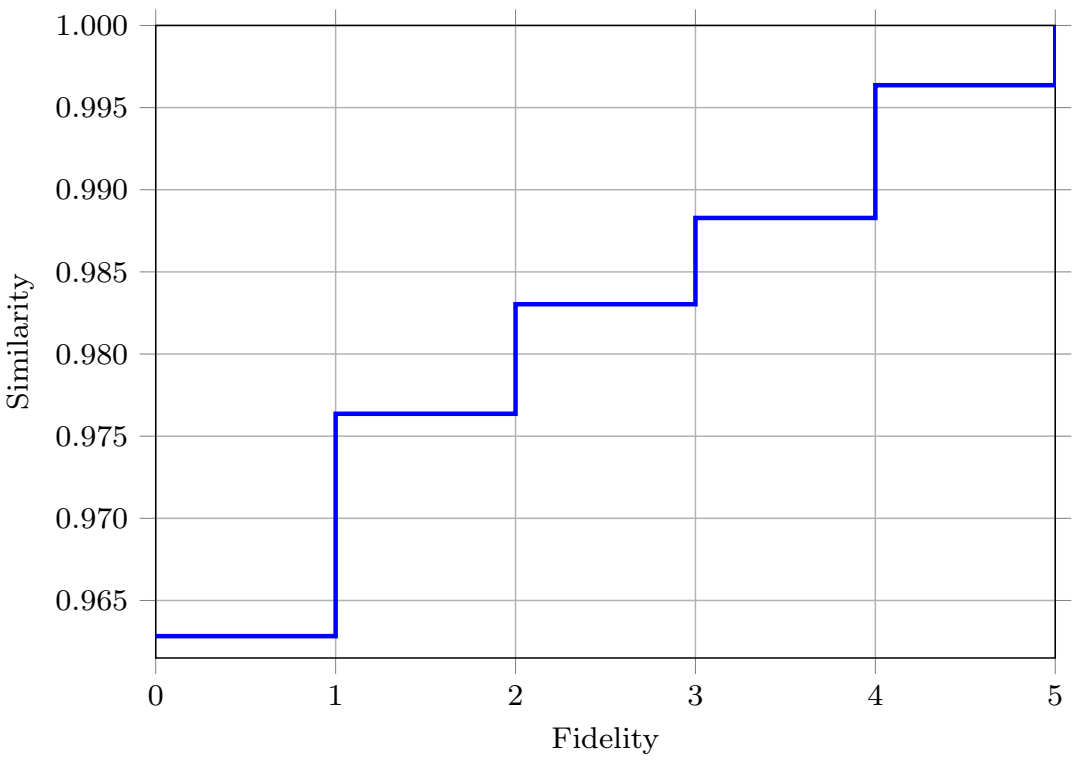

\subsection{Randomness}

\begin{figure}[htbp]
\centering
\includegraphics[width=0.75\linewidth]{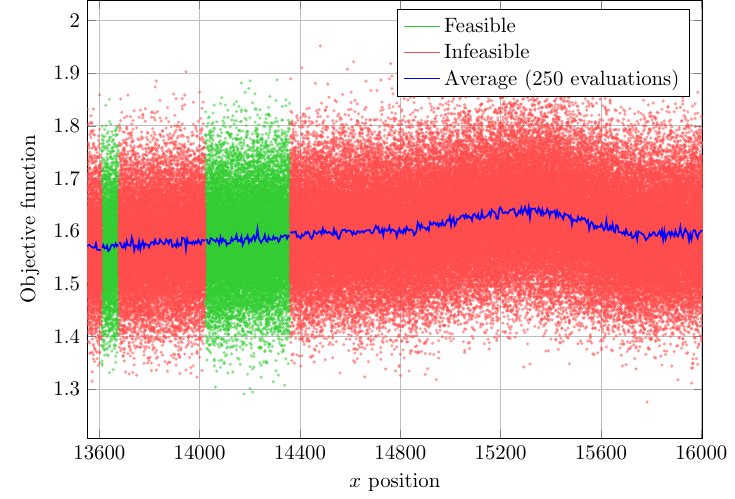}
\caption{Average of $250$~evaluations per point when changing $x$ position values}
\label{fig:repetition_x_changing}
\end{figure}

Stochastic optimization often deals with the expected value of the objective rather than its exact value. It is therefore important for these solvers to know how many evaluations they need to reliably approximate it.
\Cref{fig:repetition_same_pt_turbine_1} shows how fast the expected value of the objective function of \amon{3} converges, giving an idea of how many evaluations are needed to estimate it for one point.
Below $200$~evaluations, the mean is still very unstable, which hints at the high level of randomness present in wind farm energy production. Denote the position of a turbine by $(x, y) \in \R^2$. \cref{fig:repetition_x_changing} shows how the average evolves when changing the $x$ position of one turbine.
The fixed-seed version of this test is shown in \cref{fig:single_var_positions}.

\begin{figure}[htbp]
\centering
\includestandalone[width=0.75\linewidth]{figs/repetition_same_point_average}
\caption{Average when evaluating the same point}
\label{fig:repetition_same_pt_turbine_1}
\end{figure}

\subsection{Optimization variables}

A few isolation tests are made on the optimization variables, in order to see their individual effects on the objective function and on the constraints. All of these tests are made in \amon{3} with the same seed.

\begin{figure}[htbp]
    \centering
    \begin{subfigure}{\textwidth}
        \centering
        \begin{tikzpicture}
\begin{axis}[
    width=12cm,
    height=9cm,
    xlabel={$x$ position [m]},
    ylabel={Objective function},
    xmin=13552, xmax=16005,
    scaled x ticks=false,
    xtick={13600,14000,14400,14800,15200,15600,16000},
    xticklabel style={/pgf/number format/fixed, /pgf/number format/1000 sep={}},
    grid=both,
    legend cell align={left},
    legend pos=south east,
    yticklabel style={/pgf/number format/fixed, /pgf/number format/precision=3, /pgf/number format/fixed zerofill},
    unbounded coords=jump,
]
\addplot[green, line width=1pt, forget plot] table[x=x, y=obj] {
x obj
13610.87 1.462364
13615.78 1.462505
13620.68 1.462644
13625.59 1.462786
13630.50 1.462927
13635.40 1.463068
13640.31 1.463206
13645.21 1.463345
13650.12 1.463481
13655.03 1.463615
13659.93 1.463750
13664.84 1.463885
13669.74 1.464017
13674.65 1.464151
nan nan
14027.88 1.471574
14032.79 1.471696
14037.69 1.471821
14042.60 1.471947
14047.51 1.472073
14052.41 1.472200
14057.32 1.472328
14062.22 1.472456
14067.13 1.472586
14072.04 1.472717
14076.94 1.472851
14081.85 1.472988
14086.75 1.473128
14091.66 1.473270
14096.57 1.473413
14101.47 1.473556
14106.38 1.473702
14111.28 1.473850
14116.19 1.474003
14121.10 1.474159
14126.00 1.474320
14130.91 1.474484
14135.81 1.474649
14140.72 1.474815
14145.63 1.474984
14150.53 1.475153
14155.44 1.475326
14160.34 1.475498
14165.25 1.475672
14170.16 1.475846
14175.06 1.476020
14179.97 1.476196
14184.87 1.476377
14189.78 1.476559
14194.69 1.476745
14199.59 1.476932
14204.50 1.477119
14209.40 1.477306
14214.31 1.477495
14219.22 1.477682
14224.12 1.477869
14229.03 1.478054
14233.93 1.478240
14238.84 1.478428
14243.75 1.478616
14248.65 1.478803
14253.56 1.478988
14258.46 1.479173
14263.37 1.479357
14268.28 1.479542
14273.18 1.479726
14278.09 1.479909
14282.99 1.480094
14287.90 1.480280
14292.81 1.480472
14297.71 1.480667
14302.62 1.480863
14307.52 1.481063
14312.43 1.481260
14317.34 1.481453
14322.24 1.481645
14327.15 1.481835
14332.05 1.482028
14336.96 1.482223
14341.87 1.482417
14346.77 1.482604
14351.68 1.482789
14356.58 1.482973
};
\addplot[red, line width=1pt, forget plot] table[x=x, y=obj] {
x obj
13552.00 1.460606
13556.91 1.460757
13561.81 1.460907
13566.72 1.461056
13571.62 1.461207
13576.53 1.461357
13581.44 1.461506
13586.34 1.461653
13591.25 1.461798
13596.15 1.461939
13601.06 1.462081
13605.97 1.462222
nan nan
13679.56 1.464284
13684.46 1.464416
13689.37 1.464545
13694.27 1.464672
13699.18 1.464797
13704.09 1.464919
13708.99 1.465041
13713.90 1.465159
13718.80 1.465276
13723.71 1.465391
13728.62 1.465504
13733.52 1.465615
13738.43 1.465726
13743.33 1.465836
13748.24 1.465947
13753.15 1.466058
13758.05 1.466169
13762.96 1.466280
13767.86 1.466390
13772.77 1.466499
13777.68 1.466606
13782.58 1.466710
13787.49 1.466810
13792.39 1.466912
13797.30 1.467012
13802.21 1.467112
13807.11 1.467210
13812.02 1.467308
13816.92 1.467405
13821.83 1.467502
13826.74 1.467597
13831.64 1.467692
13836.55 1.467784
13841.45 1.467875
13846.36 1.467965
13851.27 1.468055
13856.17 1.468144
13861.08 1.468234
13865.98 1.468324
13870.89 1.468412
13875.80 1.468501
13880.70 1.468590
13885.61 1.468681
13890.51 1.468774
13895.42 1.468864
13900.33 1.468954
13905.23 1.469044
13910.14 1.469136
13915.04 1.469230
13919.95 1.469324
13924.86 1.469416
13929.76 1.469509
13934.67 1.469603
13939.57 1.469699
13944.48 1.469796
13949.39 1.469892
13954.29 1.469988
13959.20 1.470087
13964.10 1.470187
13969.01 1.470285
13973.92 1.470385
13978.82 1.470486
13983.73 1.470588
13988.63 1.470693
13993.54 1.470798
13998.45 1.470905
14003.35 1.471013
14008.26 1.471124
14013.16 1.471234
14018.07 1.471345
14022.98 1.471458
nan nan
14361.49 1.483156
14366.40 1.483337
14371.30 1.483510
14376.21 1.483678
14381.11 1.483845
14386.02 1.484011
14390.93 1.484174
14395.83 1.484336
14400.74 1.484498
14405.64 1.484658
14410.55 1.484819
14415.46 1.484979
14420.36 1.485136
14425.27 1.485290
14430.17 1.485437
14435.08 1.485578
14439.99 1.485715
14444.89 1.485850
14449.80 1.485978
14454.70 1.486099
14459.61 1.486214
14464.52 1.486337
14469.42 1.486424
14474.33 1.486523
14479.23 1.486632
14484.14 1.486730
14489.05 1.486825
14493.95 1.486915
14498.86 1.486998
14503.76 1.487077
14508.67 1.487158
14513.58 1.487229
14518.48 1.487286
14523.39 1.487359
14528.29 1.487437
14533.20 1.487519
14538.11 1.487607
14543.01 1.487693
14547.92 1.487758
14552.82 1.487830
14557.73 1.487922
14562.64 1.488010
14567.54 1.488094
14572.45 1.488184
14577.35 1.488281
14582.26 1.488361
14587.17 1.488459
14592.07 1.488543
14596.98 1.488648
14601.88 1.488761
14606.79 1.488882
14611.70 1.489002
14616.60 1.489124
14621.51 1.489242
14626.41 1.489363
14631.32 1.489483
14636.23 1.489601
14641.13 1.489719
14646.04 1.489844
14650.94 1.489960
14655.85 1.490073
14660.76 1.490188
14665.66 1.490302
14670.57 1.490420
14675.47 1.490533
14680.38 1.490658
14685.29 1.490769
14690.19 1.490879
14695.10 1.490990
14700.00 1.491103
14704.91 1.491216
14709.82 1.491316
14714.72 1.491412
14719.63 1.491508
14724.53 1.491599
14729.44 1.491692
14734.35 1.491777
14739.25 1.491873
14744.16 1.491970
14749.06 1.492050
14753.97 1.492143
14758.88 1.492221
14763.78 1.492314
14768.69 1.492399
14773.59 1.492526
14778.50 1.492618
14783.41 1.492705
14788.31 1.492809
14793.22 1.492925
14798.12 1.493041
14803.03 1.493150
14807.94 1.493287
14812.84 1.493405
14817.75 1.493539
14822.65 1.493677
14827.56 1.493831
14832.47 1.493990
14837.37 1.494155
14842.28 1.494341
14847.18 1.494546
14852.09 1.494765
14857.00 1.494988
14861.90 1.495231
14866.81 1.495480
14871.71 1.495752
14876.62 1.496032
14881.53 1.496331
14886.43 1.496637
14891.34 1.496961
14896.24 1.497318
14901.15 1.497683
14906.06 1.498077
14910.96 1.498477
14915.87 1.498885
14920.77 1.499310
14925.68 1.499762
14930.59 1.500222
14935.49 1.500690
14940.40 1.501170
14945.30 1.501661
14950.21 1.502153
14955.12 1.502661
14960.02 1.503172
14964.93 1.503697
14969.83 1.504234
14974.74 1.504793
14979.65 1.505355
14984.55 1.505902
14989.46 1.506472
14994.36 1.507047
14999.27 1.507625
15004.18 1.508196
15009.08 1.508768
15013.99 1.509342
15018.89 1.509900
15023.80 1.510457
15028.71 1.511002
15033.61 1.511537
15038.52 1.512069
15043.42 1.512613
15048.33 1.513134
15053.24 1.513652
15058.14 1.514150
15063.05 1.514643
15067.95 1.515121
15072.86 1.515596
15077.77 1.516056
15082.67 1.516508
15087.58 1.516940
15092.48 1.517347
15097.39 1.517756
15102.30 1.518144
15107.20 1.518512
15112.11 1.518842
15117.01 1.519188
15121.92 1.519509
15126.83 1.519832
15131.73 1.520127
15136.64 1.520419
15141.54 1.520690
15146.45 1.520960
15151.36 1.521204
15156.26 1.521444
15161.17 1.521662
15166.07 1.521877
15170.98 1.522076
15175.89 1.522266
15180.79 1.522431
15185.70 1.522611
15190.60 1.522775
15195.51 1.522932
15200.42 1.523089
15205.32 1.523229
15210.23 1.523354
15215.13 1.523488
15220.04 1.523613
15224.95 1.523746
15229.85 1.523854
15234.76 1.523963
15239.66 1.524074
15244.57 1.524149
15249.48 1.524253
15254.38 1.524343
15259.29 1.524437
15264.19 1.524519
15269.10 1.524568
15274.01 1.524622
15278.91 1.524660
15283.82 1.524687
15288.72 1.524705
15293.63 1.524689
15298.54 1.524699
15303.44 1.524698
15308.35 1.524676
15313.25 1.524631
15318.16 1.524587
15323.07 1.524522
15327.97 1.524486
15332.88 1.524412
15337.78 1.524305
15342.69 1.524180
15347.60 1.524040
15352.50 1.523893
15357.41 1.523734
15362.31 1.523555
15367.22 1.523362
15372.13 1.523126
15377.03 1.522872
15381.94 1.522620
15386.84 1.522329
15391.75 1.522022
15396.66 1.521689
15401.56 1.521357
15406.47 1.520986
15411.37 1.520614
15416.28 1.520226
15421.19 1.519833
15426.09 1.519435
15431.00 1.519040
15435.90 1.518588
15440.81 1.518125
15445.72 1.517623
15450.62 1.517155
15455.53 1.516656
15460.43 1.516138
15465.34 1.515594
15470.25 1.515094
15475.15 1.514556
15480.06 1.514049
15484.96 1.513480
15489.87 1.512922
15494.78 1.512327
15499.68 1.511707
15504.59 1.511096
15509.49 1.510496
15514.40 1.509928
15519.31 1.509353
15524.21 1.508736
15529.12 1.508136
15534.02 1.507509
15538.93 1.506888
15543.84 1.506252
15548.74 1.505616
15553.65 1.504954
15558.55 1.504291
15563.46 1.503630
15568.37 1.502972
15573.27 1.502331
15578.18 1.501687
15583.08 1.501044
15587.99 1.500422
15592.90 1.499775
15597.80 1.499138
15602.71 1.498519
15607.61 1.497882
15612.52 1.497282
15617.43 1.496680
15622.33 1.496074
15627.24 1.495438
15632.14 1.494823
15637.05 1.494213
15641.96 1.493623
15646.86 1.493067
15651.77 1.492510
15656.67 1.491942
15661.58 1.491417
15666.49 1.490904
15671.39 1.490368
15676.30 1.489864
15681.20 1.489386
15686.11 1.488911
15691.02 1.488476
15695.92 1.488028
15700.83 1.487603
15705.73 1.487226
15710.64 1.486829
15715.55 1.486428
15720.45 1.486041
15725.36 1.485673
15730.26 1.485317
15735.17 1.485017
15740.08 1.484706
15744.98 1.484405
15749.89 1.484116
15754.79 1.483839
15759.70 1.483582
15764.61 1.483369
15769.51 1.483145
15774.42 1.482941
15779.32 1.482771
15784.23 1.482612
15789.14 1.482469
15794.04 1.482353
15798.95 1.482263
15803.85 1.482168
15808.76 1.482082
15813.67 1.482029
15818.57 1.481979
15823.48 1.481958
15828.38 1.481955
15833.29 1.481963
15838.20 1.481980
15843.10 1.482017
15848.01 1.482065
15852.91 1.482123
15857.82 1.482196
15862.73 1.482292
15867.63 1.482399
15872.54 1.482516
15877.44 1.482642
15882.35 1.482763
15887.26 1.482903
15892.16 1.483046
15897.07 1.483205
15901.97 1.483373
15906.88 1.483546
15911.79 1.483726
15916.69 1.483904
15921.60 1.484086
15926.50 1.484274
15931.41 1.484451
15936.32 1.484630
15941.22 1.484827
15946.13 1.485023
15951.03 1.485230
15955.94 1.485439
15960.85 1.485646
15965.75 1.485852
15970.66 1.486053
15975.56 1.486252
15980.47 1.486448
15985.38 1.486641
15990.28 1.486818
15995.19 1.487016
16000.09 1.487212
16005.00 1.487390
};

\addlegendimage{green, line width=1pt}
\addlegendentry{Feasible}
\addlegendimage{red, line width=1pt}
\addlegendentry{Infeasible}
\end{axis}
\end{tikzpicture}
        \caption{Effect of $x$ position}
    \end{subfigure}

    \vspace{1em}

    \begin{subfigure}{\textwidth}
        \centering
        \begin{tikzpicture}
\begin{axis}[
    width=12cm,
    height=9cm,
    xlabel={$y$ position [m]},
    ylabel={Objective function},
    xmin=-5920, xmax=-4103.64,
    scaled x ticks=false,
    xtick={-5900,-5600,-5300,-5000,-4700,-4400},
    xticklabel style={/pgf/number format/fixed, /pgf/number format/1000 sep={}},
    grid=both,
    legend cell align={left},
    legend pos=south west,
    yticklabel style={/pgf/number format/fixed, /pgf/number format/precision=3, /pgf/number format/fixed zerofill},
    unbounded coords=jump,
]
\addplot[green, line width=1pt, forget plot] table[x=x, y=obj] {
x obj
-5719.80 1.051044
-5716.16 1.051042
-5712.52 1.051021
-5708.88 1.051005
-5705.24 1.051004
-5701.60 1.050989
-5697.96 1.050979
-5694.32 1.050961
-5690.68 1.050948
-5687.04 1.050943
-5683.40 1.050939
-5679.76 1.050930
-5676.12 1.050952
-5672.48 1.050953
-5668.84 1.050952
-5665.20 1.050955
-5661.56 1.050961
-5657.92 1.050991
-5654.28 1.051009
-5650.64 1.051017
-5647.00 1.051036
-5643.36 1.051076
-5639.72 1.051095
-5636.08 1.051125
-5632.44 1.051142
-5628.80 1.051191
-5625.16 1.051218
-5621.52 1.051230
-5617.88 1.051253
-5614.24 1.051281
-5610.60 1.051308
-5606.96 1.051342
-5603.32 1.051358
-5599.68 1.051396
-5596.04 1.051420
-5592.40 1.051454
-5588.76 1.051478
-5585.12 1.051499
-5581.48 1.051524
-5577.84 1.051546
-5574.20 1.051566
-5570.56 1.051589
-5566.92 1.051613
-5563.28 1.051631
-5559.64 1.051660
-5556.00 1.051684
-5552.36 1.051701
-5548.72 1.051719
-5545.08 1.051738
-5541.44 1.051762
-5537.80 1.051779
-5534.16 1.051790
-5530.52 1.051802
-5526.88 1.051818
-5523.24 1.051822
-5519.60 1.051830
-5515.96 1.051836
-5512.32 1.051846
-5508.68 1.051846
-5505.04 1.051853
-5501.40 1.051863
-5497.76 1.051875
-5494.12 1.051883
-5490.48 1.051887
-5486.84 1.051895
-5483.20 1.051906
-5479.56 1.051909
-5475.92 1.051920
-5472.28 1.051922
-5468.64 1.051931
-5465.00 1.051925
-5461.36 1.051929
-5457.72 1.051940
-5454.08 1.051949
-5450.44 1.051959
-5446.80 1.051961
-5443.16 1.051971
-5439.52 1.051985
-5435.88 1.051999
-5432.24 1.052016
-5428.60 1.052023
-5424.96 1.052042
-5421.32 1.052060
-5417.68 1.052077
-5414.04 1.052099
-5410.40 1.052118
-5406.76 1.052149
-5403.12 1.052180
-5399.48 1.052211
-5395.84 1.052240
-5392.20 1.052275
-5388.56 1.052305
-5384.92 1.052342
-5381.28 1.052377
-5377.64 1.052410
-5374.00 1.052446
-5370.36 1.052496
-5366.72 1.052542
-5363.08 1.052596
-5359.44 1.052652
-5355.80 1.052699
-5352.16 1.052749
-5348.52 1.052797
-5344.88 1.052861
-5341.24 1.052899
-5337.60 1.052945
-5333.96 1.052994
-5330.32 1.053048
-5326.68 1.053103
-5323.04 1.053163
-5319.40 1.053223
-5315.76 1.053277
-5312.12 1.053339
-5308.48 1.053388
-5304.84 1.053460
-5301.20 1.053511
-5297.56 1.053576
-5293.92 1.053637
-5290.28 1.053684
-5286.64 1.053752
-5283.00 1.053833
-5279.36 1.053898
-5275.72 1.053958
-5272.08 1.054028
-5268.44 1.054093
-5264.80 1.054156
-5261.16 1.054230
-5257.52 1.054277
-5253.88 1.054341
-5250.24 1.054401
-5246.60 1.054472
-5242.96 1.054530
-5239.32 1.054588
-5235.68 1.054662
-5232.04 1.054721
-5228.40 1.054782
-5224.76 1.054850
-5221.12 1.054913
-5217.48 1.054978
-5213.84 1.055036
-5210.20 1.055098
-5206.56 1.055164
-5202.92 1.055228
-5199.28 1.055285
-5195.64 1.055350
-5192.00 1.055412
nan nan
-4456.72 1.054138
-4453.08 1.053974
-4449.44 1.053812
-4445.80 1.053652
-4442.16 1.053488
-4438.52 1.053317
-4434.88 1.053149
-4431.24 1.052980
-4427.60 1.052809
-4423.96 1.052638
-4420.32 1.052466
-4416.68 1.052288
-4413.04 1.052115
-4409.40 1.051939
-4405.76 1.051756
-4402.12 1.051570
-4398.48 1.051388
-4394.84 1.051205
-4391.20 1.051020
-4387.56 1.050837
-4383.92 1.050652
-4380.28 1.050469
-4376.64 1.050288
-4373.00 1.050106
-4369.36 1.049921
-4365.72 1.049725
-4362.08 1.049535
-4358.44 1.049355
-4354.80 1.049171
-4351.16 1.048985
-4347.52 1.048801
-4343.88 1.048619
-4340.24 1.048439
-4336.60 1.048261
-4332.96 1.048083
-4329.32 1.047887
-4325.68 1.047709
-4322.04 1.047537
-4318.40 1.047367
-4314.76 1.047196
-4311.12 1.047023
-4307.48 1.046849
-4303.84 1.046681
-4300.20 1.046513
-4296.56 1.046343
-4292.92 1.046166
-4289.28 1.045999
-4285.64 1.045831
-4282.00 1.045665
-4278.36 1.045497
-4274.72 1.045321
-4271.08 1.045154
-4267.44 1.044987
-4263.80 1.044823
-4260.16 1.044660
-4256.52 1.044502
-4252.88 1.044344
-4249.24 1.044188
-4245.60 1.044030
-4241.96 1.043874
-4238.32 1.043714
-4234.68 1.043548
-4231.04 1.043387
-4227.40 1.043229
-4223.76 1.043075
-4220.12 1.042916
-4216.48 1.042758
};
\addplot[red, line width=1pt, forget plot] table[x=x, y=obj] {
x obj
-5920.00 1.054147
-5916.36 1.054072
-5912.72 1.053995
-5909.08 1.053912
-5905.44 1.053834
-5901.80 1.053751
-5898.16 1.053660
-5894.52 1.053581
-5890.88 1.053503
-5887.24 1.053422
-5883.60 1.053342
-5879.96 1.053260
-5876.32 1.053182
-5872.68 1.053107
-5869.04 1.053023
-5865.40 1.052944
-5861.76 1.052871
-5858.12 1.052799
-5854.48 1.052729
-5850.84 1.052657
-5847.20 1.052590
-5843.56 1.052518
-5839.92 1.052447
-5836.28 1.052380
-5832.64 1.052318
-5829.00 1.052249
-5825.36 1.052181
-5821.72 1.052123
-5818.08 1.052063
-5814.44 1.052007
-5810.80 1.051943
-5807.16 1.051883
-5803.52 1.051834
-5799.88 1.051779
-5796.24 1.051725
-5792.60 1.051678
-5788.96 1.051632
-5785.32 1.051583
-5781.68 1.051534
-5778.04 1.051485
-5774.40 1.051444
-5770.76 1.051399
-5767.12 1.051357
-5763.48 1.051316
-5759.84 1.051287
-5756.20 1.051256
-5752.56 1.051227
-5748.92 1.051196
-5745.28 1.051183
-5741.64 1.051156
-5738.00 1.051131
-5734.36 1.051108
-5730.72 1.051096
-5727.08 1.051078
-5723.44 1.051062
nan nan
-5188.36 1.055473
-5184.72 1.055532
-5181.08 1.055593
-5177.44 1.055660
-5173.80 1.055721
-5170.16 1.055780
-5166.52 1.055847
-5162.88 1.055909
-5159.24 1.055973
-5155.60 1.056034
-5151.96 1.056092
-5148.32 1.056152
-5144.68 1.056210
-5141.04 1.056274
-5137.40 1.056330
-5133.76 1.056384
-5130.12 1.056436
-5126.48 1.056486
-5122.84 1.056538
-5119.20 1.056587
-5115.56 1.056632
-5111.92 1.056677
-5108.28 1.056720
-5104.64 1.056763
-5101.00 1.056802
-5097.36 1.056841
-5093.72 1.056872
-5090.08 1.056912
-5086.44 1.056940
-5082.80 1.056971
-5079.16 1.056990
-5075.52 1.057011
-5071.88 1.057038
-5068.24 1.057058
-5064.60 1.057078
-5060.96 1.057088
-5057.32 1.057117
-5053.68 1.057142
-5050.04 1.057164
-5046.40 1.057172
-5042.76 1.057179
-5039.12 1.057204
-5035.48 1.057216
-5031.84 1.057226
-5028.20 1.057245
-5024.56 1.057264
-5020.92 1.057281
-5017.28 1.057285
-5013.64 1.057291
-5010.00 1.057304
-5006.36 1.057312
-5002.72 1.057313
-4999.08 1.057327
-4995.44 1.057327
-4991.80 1.057326
-4988.16 1.057311
-4984.52 1.057326
-4980.88 1.057330
-4977.24 1.057314
-4973.60 1.057318
-4969.96 1.057320
-4966.32 1.057332
-4962.68 1.057328
-4959.04 1.057321
-4955.40 1.057321
-4951.76 1.057327
-4948.12 1.057328
-4944.48 1.057321
-4940.84 1.057328
-4937.20 1.057338
-4933.56 1.057341
-4929.92 1.057339
-4926.28 1.057336
-4922.64 1.057338
-4919.00 1.057339
-4915.36 1.057337
-4911.72 1.057340
-4908.08 1.057344
-4904.44 1.057349
-4900.80 1.057346
-4897.16 1.057346
-4893.52 1.057332
-4889.88 1.057330
-4886.24 1.057328
-4882.60 1.057339
-4878.96 1.057341
-4875.32 1.057344
-4871.68 1.057350
-4868.04 1.057357
-4864.40 1.057363
-4860.76 1.057355
-4857.12 1.057348
-4853.48 1.057364
-4849.84 1.057361
-4846.20 1.057364
-4842.56 1.057356
-4838.92 1.057356
-4835.28 1.057356
-4831.64 1.057353
-4828.00 1.057351
-4824.36 1.057345
-4820.72 1.057360
-4817.08 1.057369
-4813.44 1.057371
-4809.80 1.057372
-4806.16 1.057374
-4802.52 1.057388
-4798.88 1.057388
-4795.24 1.057400
-4791.60 1.057418
-4787.96 1.057424
-4784.32 1.057434
-4780.68 1.057441
-4777.04 1.057465
-4773.40 1.057492
-4769.76 1.057503
-4766.12 1.057536
-4762.48 1.057564
-4758.84 1.057575
-4755.20 1.057602
-4751.56 1.057619
-4747.92 1.057644
-4744.28 1.057663
-4740.64 1.057687
-4737.00 1.057712
-4733.36 1.057743
-4729.72 1.057763
-4726.08 1.057797
-4722.44 1.057819
-4718.80 1.057839
-4715.16 1.057877
-4711.52 1.057908
-4707.88 1.057934
-4704.24 1.057963
-4700.60 1.057997
-4696.96 1.058031
-4693.32 1.058069
-4689.68 1.058099
-4686.04 1.058142
-4682.40 1.058186
-4678.76 1.058230
-4675.12 1.058260
-4671.48 1.058276
-4667.84 1.058299
-4664.20 1.058338
-4660.56 1.058370
-4656.92 1.058387
-4653.28 1.058405
-4649.64 1.058423
-4646.00 1.058436
-4642.36 1.058443
-4638.72 1.058449
-4635.08 1.058449
-4631.44 1.058440
-4627.80 1.058441
-4624.16 1.058416
-4620.52 1.058395
-4616.88 1.058374
-4613.24 1.058355
-4609.60 1.058328
-4605.96 1.058300
-4602.32 1.058265
-4598.68 1.058221
-4595.04 1.058179
-4591.40 1.058130
-4587.76 1.058083
-4584.12 1.058027
-4580.48 1.057975
-4576.84 1.057920
-4573.20 1.057858
-4569.56 1.057791
-4565.92 1.057719
-4562.28 1.057650
-4558.64 1.057582
-4555.00 1.057505
-4551.36 1.057422
-4547.72 1.057336
-4544.08 1.057245
-4540.44 1.057151
-4536.80 1.057051
-4533.16 1.056945
-4529.52 1.056840
-4525.88 1.056729
-4522.24 1.056617
-4518.60 1.056501
-4514.96 1.056381
-4511.32 1.056257
-4507.68 1.056133
-4504.04 1.056006
-4500.40 1.055875
-4496.76 1.055741
-4493.12 1.055603
-4489.48 1.055466
-4485.84 1.055327
-4482.20 1.055189
-4478.56 1.055048
-4474.92 1.054903
-4471.28 1.054750
-4467.64 1.054599
-4464.00 1.054448
-4460.36 1.054293
nan nan
-4212.84 1.042601
-4209.20 1.042444
-4205.56 1.042289
-4201.92 1.042140
-4198.28 1.041984
-4194.64 1.041829
-4191.00 1.041679
-4187.36 1.041529
-4183.72 1.041376
-4180.08 1.041224
-4176.44 1.041078
-4172.80 1.040926
-4169.16 1.040777
-4165.52 1.040629
-4161.88 1.040481
-4158.24 1.040335
-4154.60 1.040184
-4150.96 1.040036
-4147.32 1.039884
-4143.68 1.039734
-4140.04 1.039589
-4136.40 1.039441
-4132.76 1.039296
-4129.12 1.039148
-4125.48 1.039002
-4121.84 1.038856
-4118.20 1.038710
-4114.56 1.038564
-4110.92 1.038418
-4107.28 1.038271
-4103.64 1.038127
};

\addlegendimage{green, line width=1pt}
\addlegendentry{Feasible}
\addlegendimage{red, line width=1pt}
\addlegendentry{Infeasible}
\end{axis}
\end{tikzpicture}
        \caption{Effect of $y$ position}
    \end{subfigure}
    \caption{Objective function when changing one turbine's position along (a) the $x$ axis and (b) the $y$ axis}
    \label{fig:single_var_positions}
\end{figure}
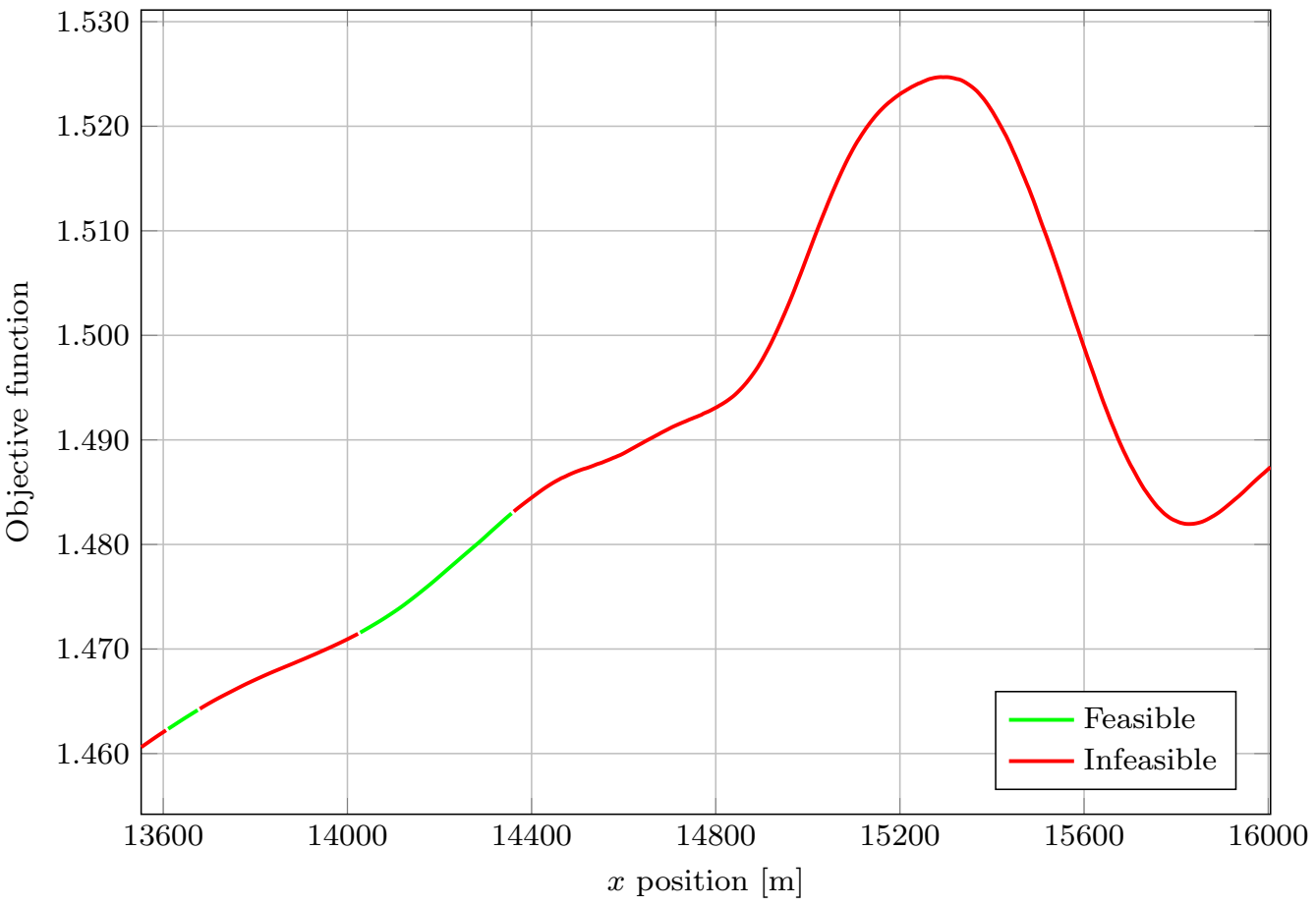
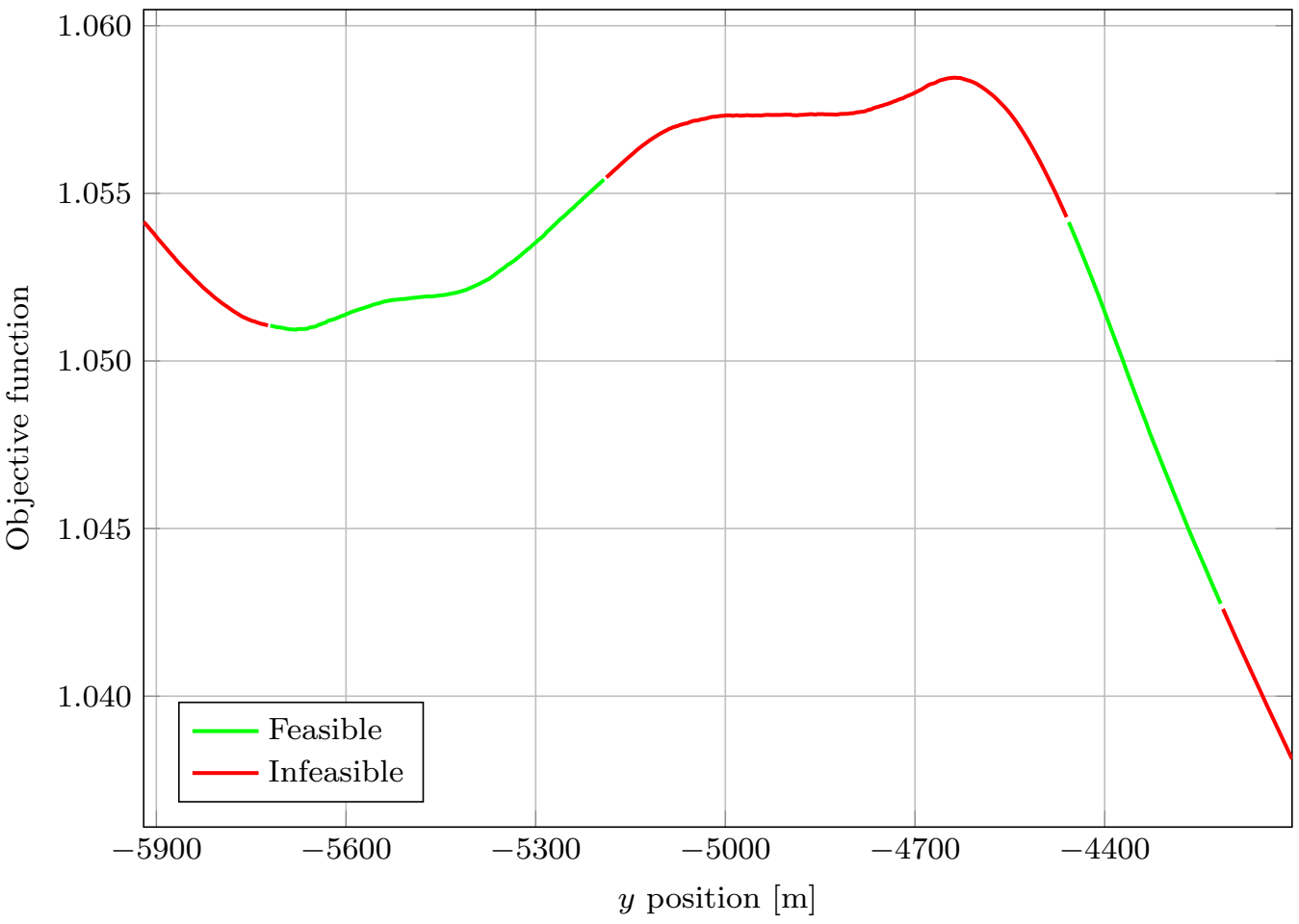

\begin{figure}[htbp]
    \centering

    \begin{subfigure}{0.8\textwidth}
        \centering
        \includegraphics[width=\linewidth]{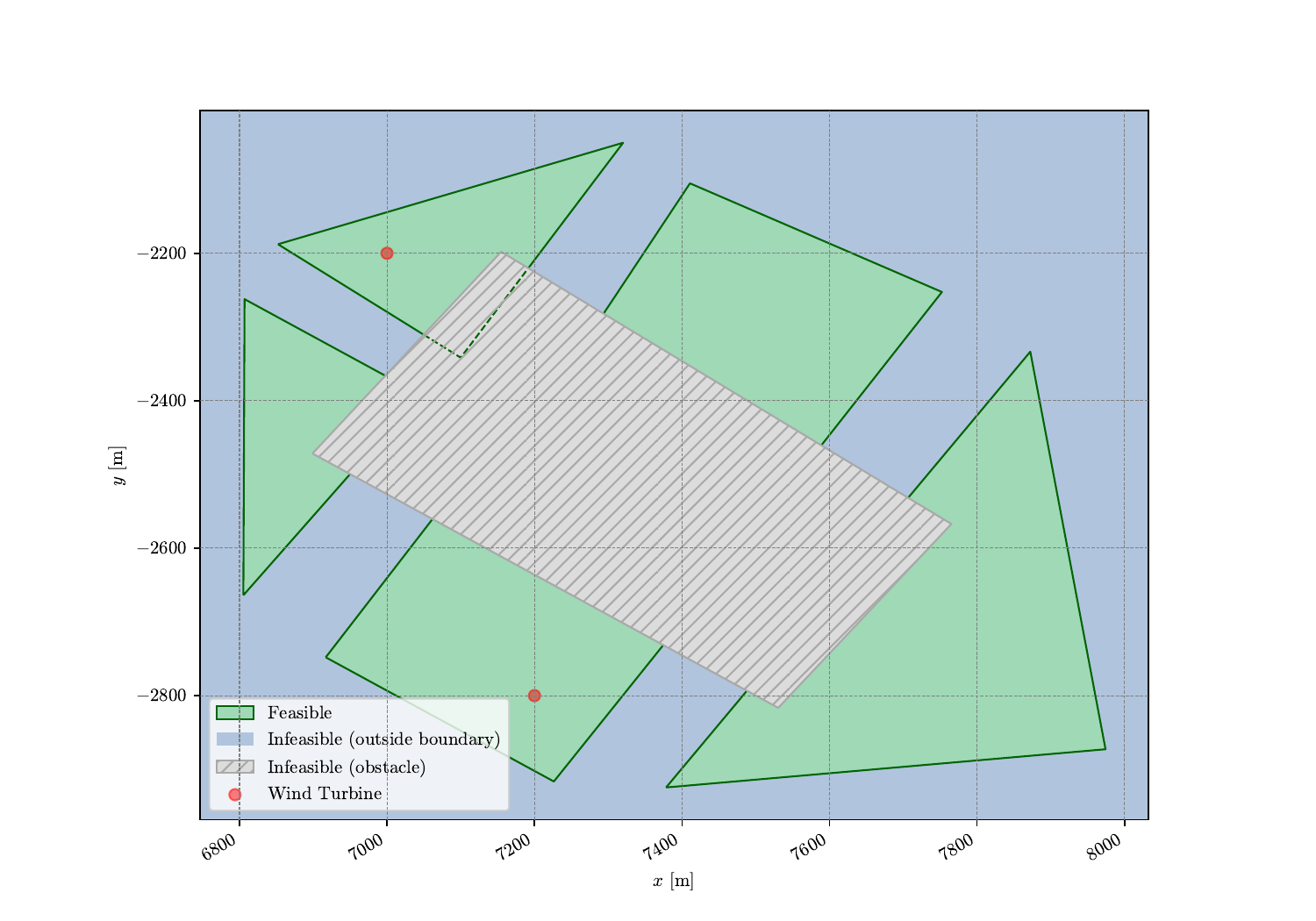}
        \caption{Before adding a third turbine}
        \label{fig:xy_pos_test_a}
    \end{subfigure}

    \vspace{1em}

    \begin{subfigure}{0.8\textwidth}
        \centering
        \includegraphics[width=\linewidth]{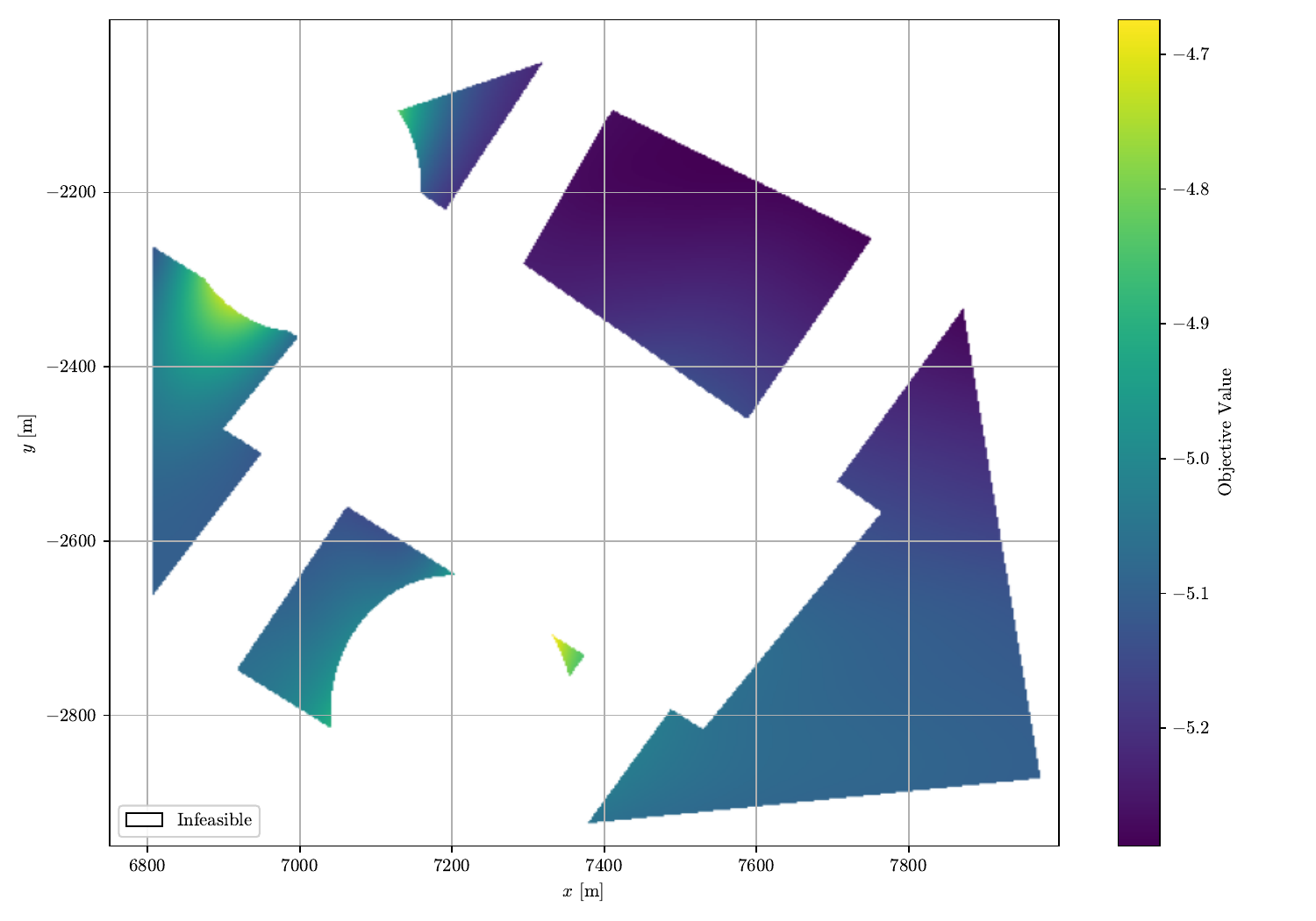}
        \caption{Effect of adding a third turbine throughout the zone}
        \label{fig:xy_pos_test_b}
    \end{subfigure}
    \caption{Illustration of \amon{3}: (a) zone layout with two turbines, (b) objective heatmap when adding a third turbine throughout the zone}
    \label{fig:xy_pos_test}
\end{figure}

\begin{figure}[htbp]
\centering
\includegraphics[width=0.7\textwidth]{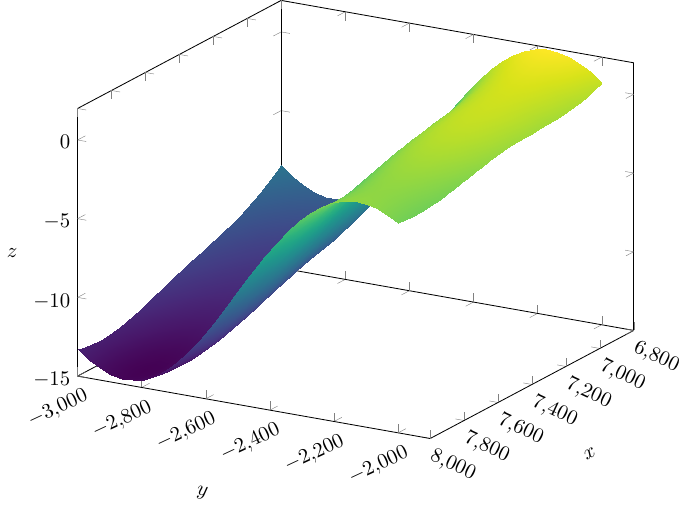}
\caption{Elevation function used in \cref{fig:xy_pos_test}}
\label{fig-elevation-1}
\end{figure}

\Cref{fig:single_var_positions} shows the evolution of the objective function when changing the $x$ or $y$ position of a single turbine. The objective function exhibits a non-linear relationship relative to these variables, which are subject to two distinct feasible sets. \Cref{fig:xy_pos_test_b} shows the effect of moving a single turbine across a zone where two other turbines are already present~(\Cref{fig:xy_pos_test_a}). The effects of the placing and spacing constraints can clearly be seen on~\Cref{fig:xy_pos_test_b}, where the points too close to turbines or outside of the allocated zone (in green colour in~\Cref{fig:xy_pos_test_a}) are white on~\Cref{fig:xy_pos_test_b}, and therefore infeasible. A strong variation in the objective function close to the turbines can also be observed, where the closer the added turbine is to the other ones, the lighter the colour in~\Cref{fig:xy_pos_test_b}, corresponding to a higher objective function. Looking at the wind data for \amon{3} (\cref{fig:available-wind-data-3}), the wind is especially frequent at $30^\circ$ and $225^\circ$. Considering the wake effect and the wind direction, the south-west region behind the left turbine has a strong wake, which explains the higher objective function in that region on~\Cref{fig:xy_pos_test_b}.
The effect of terrain elevation (\cref{fig-elevation-1}) on the objective function can also be seen in \cref{fig:xy_pos_test_b}, where the elevated region provides a higher wind speed and therefore a lower objective function.

The effect of using different turbine models can be observed in \cref{table:models_instance_3}, where changing a single turbine model changes the objective function value, but can also change the value of the spacing constraint, possibly making a point infeasible.

\begin{table}[htbp]
\centering
\begin{tabular}{c|c|c}
Turbine type $t_i$ & Objective value & Feasible \\
\hline
$0$ & $1.04650416$ & \checkmark \\
$1$ & $1.02730116$ & \checkmark \\
$2$ & $1.02558813$ & \ding{55} \\
\end{tabular}
\caption{Objective function of \amon{3} when changing the model of one turbine.
Types~$0$,~$1$, and~$2$ correspond to the turbine models~$3$,~$5$, and~$6$, the ones available in \amon{3} (\cref{section:instances}).
With Type~$2$, the turbine has a larger diameter and violates the spacing constraint}
\label{table:models_instance_3}
\end{table}

\begin{figure}[htbp]
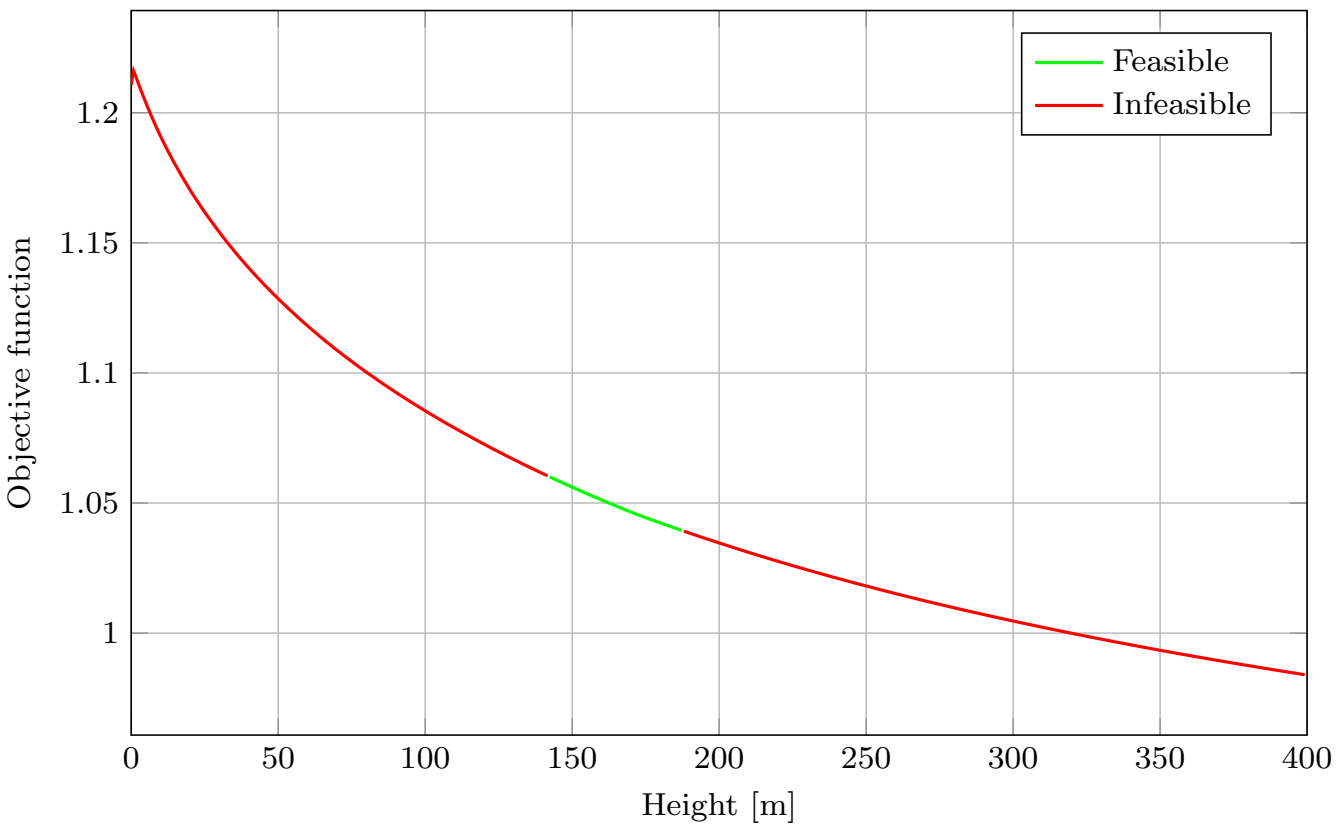

\centering
\includestandalone[width=0.75\linewidth]{figs/result_height}
\caption{Objective function of \amon{3} when changing one turbine height}
\label{fig:single_var_height}
\end{figure}

In \cref{fig:single_var_height}, the effect of changing a single turbine height can be observed. On this instance, the objective function value decreases as the height increases.

\subsection{Solver benchmarking tests}

These tests are executed with \nomad~version~4~\citep{nomad4paper}, a BBO solver based on the \mads algorithm~\citep{AuDe2006}, with \texttt{PRIMA}~\citep{prima}, an implementation of the COBYLA algorithm~\citep{cobyla94} called through \texttt{scipy.optimize.\allowbreak minimize} (SciPy version~1.18.1~\citep{scipy}), and with the \texttt{cma} Python package~\citep{pycma} (version~4.4.4) implementing the \texttt{CMA-ES} algorithm~\citep{cmaes}.

\begin{figure}[htbp]
    \centering

    \begin{subfigure}{0.8\textwidth}
        \centering
        \includegraphics[width=\linewidth]{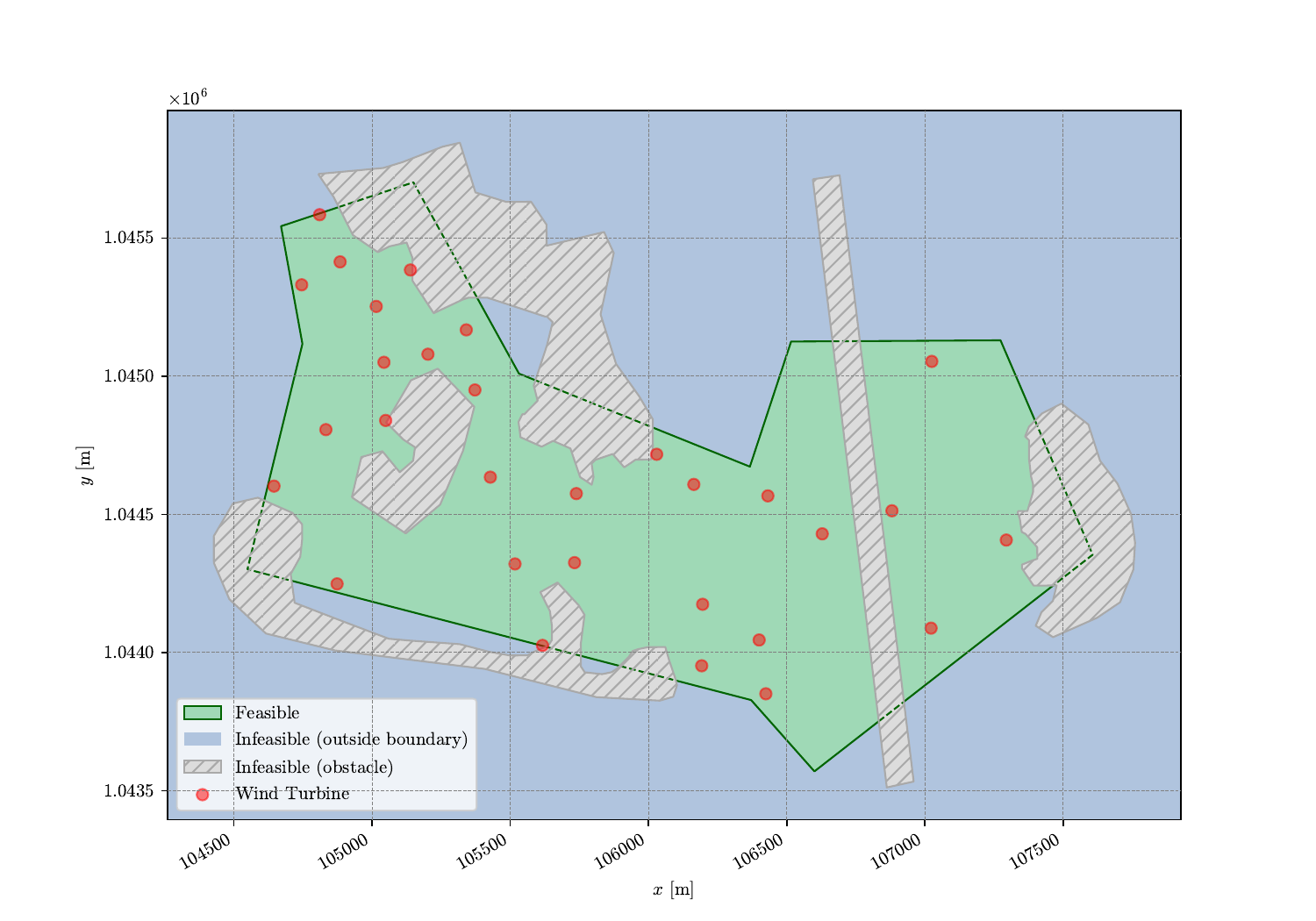}
        \caption{Initial point}
    \end{subfigure}

    \vspace{1em}

    \begin{subfigure}{0.8\textwidth}
        \centering
        \includegraphics[width=\linewidth]{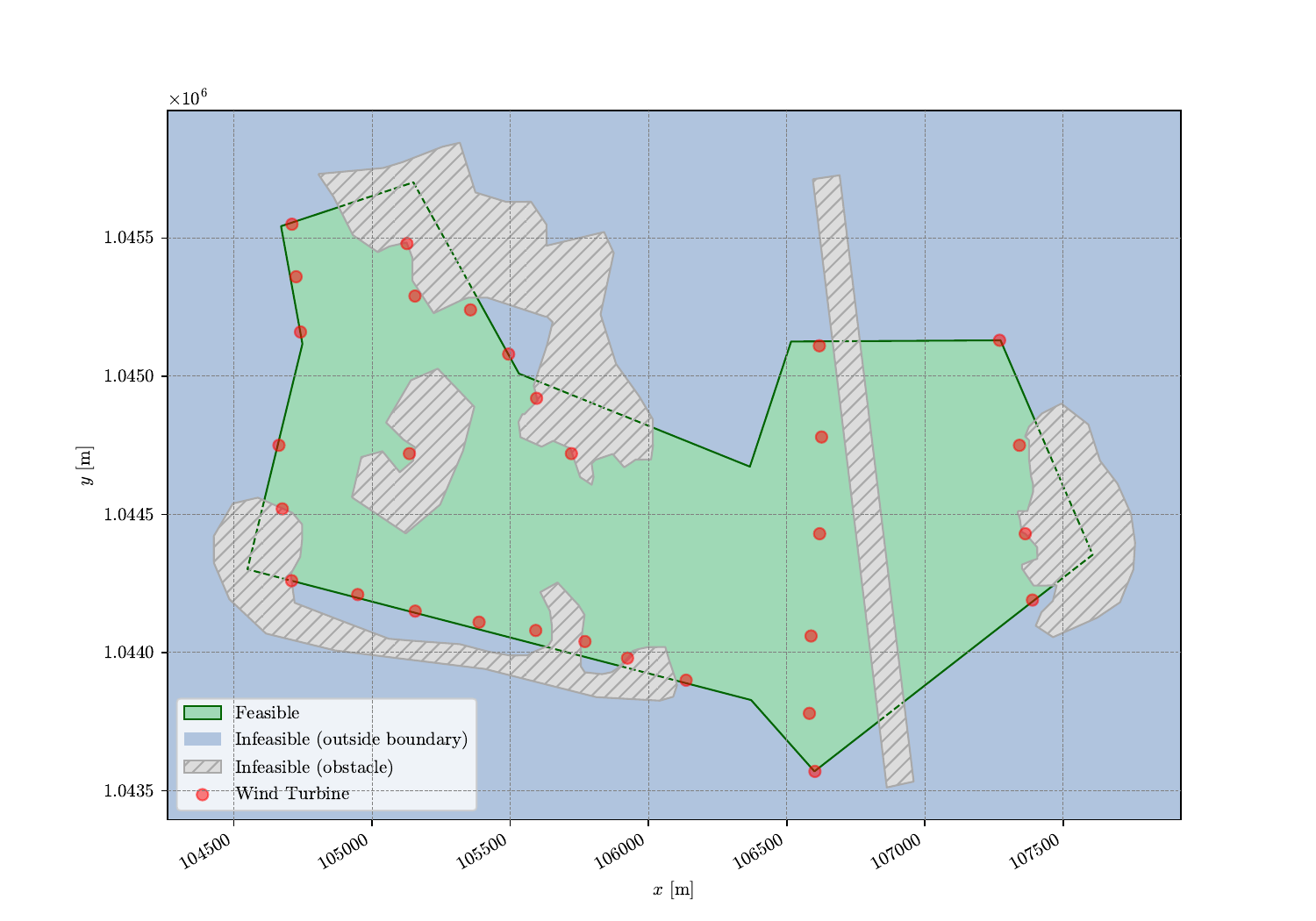}
        \caption{Solution}
    \end{subfigure}

    \caption{\nomad solution to \amon{1} visualized}
    \label{fig:nomad_instance_1_result}
\end{figure}

\begin{figure}[htbp]
\centering
\includegraphics[width=0.75\linewidth]{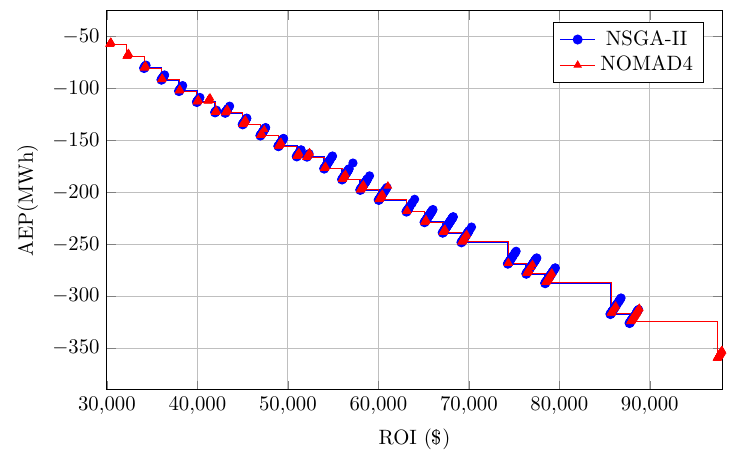}
\caption{Approximated Pareto front of \amon{8}}
\label{fig:instance-8-pareto}
\end{figure}

\cref{table:best_results} provides optimization results to guide future benchmarking experiments. In addition, the initial point and the solution found by \nomad on \amon{1} can be visualized in \cref{fig:nomad_instance_1_result}.
The Pareto front of the biobjective instance \amon{8}, approximated with \nomad's implementation of the DMultiMads algorithm~\citep{BiLedSa2020, G-2022-10} and with the \texttt{NSGA-II} algorithm~\citep{DePrAgMe2002} (\texttt{pymoo} version~0.6)~\citep{BlankDeb2020}, is presented in \cref{fig:instance-8-pareto}.

\begin{table}[htbp]
\centering
\caption{Best feasible results (random seed set to $1$), except for PRIMA on \amon{9}, for which no feasible point was found}
\label{table:best_results}
\begin{tabular}{c c c c}
\toprule
\textbf{Instance} & \texttt{NOMAD} & \texttt{CMA-ES} & \texttt{PRIMA} \\
\midrule
1 &  $-45.18568$    & $-44.24963$ & $-43.16953$  \\
2 &  $40{,}761.92$ & $47{,}558.37$ & $49{,}722.76$  \\
3 & $1.380913$  & $1.413272$ & $0.925641$  \\
4 &      $2.383298$  & $1.750468$ & $1.103947$  \\
5 &  $88{,}479.59$ & $73{,}250.67$ & $88{,}746.52$ \\
6 &    $-34.32716$  & $-34.41753$ & $-33.12969$ \\
7 &     $-4.896379$  & $-5.900018$ & $-4.894987$  \\
9 &  $41{,}003.17$ & $41{,}417.02$ & $4{,}350{,}846{,}171.11$\\
\bottomrule
\end{tabular}
\end{table}

For \amon{9}, which is constraint-free, PRIMA did not find any point satisfying the budget: its best value in \cref{table:best_results} therefore includes the penalty term of the penalized objective function~$g$ associated with the budget constraint.

\section{Concluding remarks}
\label{section:conclusion}
The \amon{} suite provides realistic blackbox optimization benchmarking problems by providing nine instances of a wind farm layout optimization problem in the form of a software tool.
Instances feature distinct objectives, constraints, and optimization variables, and offer stochasticity and multi-fidelity.
\amon{} also provides multiple categorical variables, meta and hierarchical variables controlling dimension, multi-objective instances, and freely allows creation of new customized instances and the modification of existing ones. \amon{} is coded in Python and the full code as well as installation and usage instructions are available on the GitHub page~\citep{amongithub}. Future work includes refining and developing the cost model, specifically adding workforce into the equation, as well as extending the simulator to offshore wind farms, which offer a completely different challenge. An initial benchmark is provided with solutions from \nomad, \texttt{PRIMA}, \texttt{CMA-ES}, and \texttt{NSGA-II}.

\section*{AI statement}

During the preparation of this work, generative AI tools were used as follows. L.~Biner used them as a source of inspiration to rephrase some sentences, without copying any generated text into the manuscript, to help with \LaTeX{} formatting, and to convert some figures into standalone \LaTeX{} files and draw the TikZ flowcharts. S.~{Le~Digabel} used them to check bibliographic references and to suggest language and notation corrections, which were reviewed and applied by the authors. The authors reviewed and edited all content and take full responsibility for the content of the publication.

\section*{Statements and Declarations}

\paragraph{Funding}
This work is partly supported by the NSERC Alliance-Mitacs Accelerate grant ALLRP~571311-21 (``Optimization of future energy systems'') in collaboration with Hydro-Qu\'ebec. L.~Biner received two NSERC scholarships, a scholarship from the Fonds de recherche du Qu\'ebec (FRQ), and a UPIR scholarship from Polytechnique Montr\'eal.

\paragraph{Competing interests}
The authors have no competing interests to declare that are relevant to the content of this article.

\paragraph{Data and code availability}
The source code of \amon{} is freely available under the GPL-2.0 license at \url{https://github.com/bbopt/amon}, along with the nine instances and their starting points. It can also be installed as the Python package \texttt{amon-bb}.

\paragraph{Authors' contributions}

Jos\'ephine Gobert (JG), S\'ebastien {Le~Digabel} (SLD) and Antoine Lesage-Landry (ALL) designed the initial version of \amon{}. JG developed its first implementation and benchmarks under the supervision of SLD, ALL, Merlin Keller (MK) and Julien Pelamatti (JP), with base codes and contributions from MK and JP. L\'eon Biner (LB) then took over and extended the code, becoming its main contributor, performed all the computational tests, and wrote most of the manuscript. SLD and ALL supervised the work of LB and contributed to the writing. All authors reviewed and approved the final manuscript.

\paragraph{Ethics approval and consent to participate}
Not applicable.

\paragraph{Consent for publication}
Not applicable.

\bibliographystyle{spbasic}
\bibliography{bibliography}

\pdfbookmark[1]{References}{sec-refs}

\appendix

\section[The amon instances]{The \amon{} instances}
\label[appendix]{section:instances}

In this section, an overview of each pre-made instance is presented, as well as the motivation behind its creation. Each description is followed by the output of the corresponding \texttt{instance-info} command, i.e., the parameter file of the instance.

\subsection[Amon~1]{\amon{1}}

The first instance is made to be a standard constrained problem, with continuous variables. The goal is to optimize the placement of thirty turbines over a flat terrain.

\begin{verbatim}
OBJECTIVE_FUNCTION AEP
BLACKBOX_OUTPUT    OBJ, SPACING, PLACING
WIND_TURBINES      1
WIND_DATA          2
SCALE_FACTOR       0.2
ZONE               1
NB_WIND_TURBINES   30
OPT_VARIABLES      COORDS
\end{verbatim}

\subsection[Amon~2]{\amon{2}}

The goal of the second instance is to add categorical variables to the problem.
Proposing different turbine models increases the complexity of the problem, which requires dedicated BBO solvers.
In addition, the objective function is based on the cost of the wind farm and is therefore stochastic. To make up for the added complexity, fewer turbines are used.

\begin{verbatim}
OBJECTIVE_FUNCTION ROI
BLACKBOX_OUTPUT    OBJ, SPACING, PLACING, HEIGHT
WIND_TURBINES      1, 2, 4
WIND_DATA          1
ZONE               2
NB_WIND_TURBINES   12
OPT_VARIABLES      COORDS, TYPES
\end{verbatim}

\subsection[Amon~3]{\amon{3}}

This instance adds more variables to optimize for each turbine. Specifically, the coordinates, the type, the height, and the yaw angle can be optimized for each turbine. The objective function has also been changed to LCOE.
To keep the dimension of the problem reasonable, the number of turbines has been reduced to six.

\begin{verbatim}
OBJECTIVE_FUNCTION LCOE
BLACKBOX_OUTPUT    OBJ, SPACING, PLACING, HEIGHT
WIND_TURBINES      3, 5, 6
WIND_DATA          3
ZONE               3
SCALE_FACTOR       2
NB_WIND_TURBINES   6
OPT_VARIABLES      COORDS, TYPES, HEIGHTS, YAW
\end{verbatim}

\subsection[Amon~4]{\amon{4}}

For this instance, the goal is to offer every turbine model as a design choice, and to add the budget constraint. The budget prevents the use of exclusively new and more performant turbines, as they are also more expensive.

\begin{verbatim}
OBJECTIVE_FUNCTION LCOE
BLACKBOX_OUTPUT    OBJ, SPACING, PLACING, HEIGHT, BUDGET
BUDGET             50000
WIND_TURBINES      1, 2, 3, 4, 5, 6
WIND_DATA          4
ZONE               4
NB_WIND_TURBINES   11
OPT_VARIABLES      COORDS, TYPES, HEIGHTS
\end{verbatim}

\subsection[Amon~5]{\amon{5}}

For this instance, the problem now has hierarchical variables, viz., the number of wind turbines. An elevation function is added to make the height of the terrain uneven. The zone is simplified to a rectangle, to allow a larger number of turbines and more freedom in their types. Many strategies can be applied to this instance. For example, many smaller turbines can be used, or fewer bigger ones, or a combination of both.
Maybe shorter turbines can be placed on the higher parts of the zone, while taller ones can be placed on the lower parts.

\begin{verbatim}
OBJECTIVE_FUNCTION ROI
BLACKBOX_OUTPUT    OBJ, SPACING, PLACING, HEIGHT
WIND_TURBINES      1, 3, 2, 4, 5, 6
WIND_DATA          2
ZONE               5
ELEVATION_FUNCTION 1
SCALE_FACTOR       2
NB_WIND_TURBINES   VAR
OPT_VARIABLES      COORDS, TYPES
\end{verbatim}

\subsection[Amon~6]{\amon{6}}

This instance provides a problem for constraint-free solvers, and a term penalizing infeasible points has been added to the objective.

\begin{verbatim}
OBJECTIVE_FUNCTION AEP
BLACKBOX_OUTPUT    OBJ
WIND_TURBINES      1
WIND_DATA          2
SCALE_FACTOR       2
ZONE               5
NB_WIND_TURBINES   21
OPT_VARIABLES      COORDS
CONSTRAINT_FREE    TRUE
\end{verbatim}

\subsection[Amon~7]{\amon{7}}

This instance is made to provide a lower-dimensional problem. By only having three turbines and optimizing their coordinates, there are only six degrees of freedom.

\begin{verbatim}
OBJECTIVE_FUNCTION AEP
BLACKBOX_OUTPUT    OBJ, SPACING, PLACING
ZONE               3
WIND_DATA          2
ELEVATION_FUNCTION 1
WIND_TURBINES      1
NB_WIND_TURBINES   3
OPT_VARIABLES      COORDS
\end{verbatim}

\subsection[Amon~8]{\amon{8}}

This instance provides two objectives to optimize, for biobjective solvers.

\begin{verbatim}
OBJECTIVE_FUNCTION ROI, AEP
BLACKBOX_OUTPUT    OBJ, OBJ, SPACING, PLACING
WIND_TURBINES      3, 5, 6
WIND_DATA          3
ZONE               3
SCALE_FACTOR       2
NB_WIND_TURBINES   6
OPT_VARIABLES      COORDS, TYPES
\end{verbatim}

\subsection[Amon~9]{\amon{9}}

This last instance provides a second instance for constraint-free solvers, featuring categorical variables and a stochastic aspect due to the cost model.

\begin{verbatim}
OBJECTIVE_FUNCTION ROI
BLACKBOX_OUTPUT    OBJ
BUDGET             50000
WIND_TURBINES      1, 2, 3, 4, 5, 6
WIND_DATA          4
ZONE               4
NB_WIND_TURBINES   11
OPT_VARIABLES      COORDS, TYPES, HEIGHTS
CONSTRAINT_FREE    TRUE
\end{verbatim}

\section{Writing parameter files}
\label[appendix]{app:param_files}

While \amon{} offers pre-made instances, it has been programmed with versatility in mind. One can readily modify an instance or make a new one from scratch.
The details of an instance are controlled by a parameter file.
When providing an instance number, the code finds the parameter file associated with that number and runs that parameter file.
When using the \texttt{instance-info} command (\cref{section:check_instance-info}), the code prints out the exact parameter file for that instance.

As an example, consider the parameter file of \amon{3}:
\begin{verbatim}
OBJECTIVE_FUNCTION LCOE
BLACKBOX_OUTPUT    OBJ, SPACING, PLACING, HEIGHT
WIND_TURBINES      3, 5, 6
WIND_DATA          3
ZONE               3
SCALE_FACTOR       2
NB_WIND_TURBINES   6
OPT_VARIABLES      COORDS, TYPES, HEIGHTS, YAW
\end{verbatim}
This file indicates that the objective function is the levelized cost of electricity, that it outputs the objective function followed by three constraints, that the available wind turbine models are numbers~$3$,~$5$, and~$6$, that the wind data number~$3$ is used, that zone number~$3$ is used with a scale factor of~$2$, that six wind turbines are used, and that the point file expects the coordinates of each turbine followed by their types, heights, and yaw angles.

If one wants to test a solver with only two categories, a variable number of turbines, and no constraints, the parameter file can be copied and modified as follows, with the changes shown in red:
\begin{MyVerbatim}
OBJECTIVE_FUNCTION LCOE
BLACKBOX_OUTPUT    \textcolor{red}{OBJ}
WIND_TURBINES      \textcolor{red}{3, 5}
WIND_DATA          3
ZONE               3
SCALE_FACTOR       2
NB_WIND_TURBINES   \textcolor{red}{VAR}
\textcolor{red}{CONSTRAINT_FREE    TRUE}
OPT_VARIABLES      COORDS, TYPES, HEIGHTS, YAW
\end{MyVerbatim}
This new file can be run directly, providing a new custom instance.
\Cref{table:param_file_details} presents all the details about every field in the parameter file.

\begin{table}[htbp]
\centering
\begin{tabularx}{\textwidth}{>{\ttfamily}l c X}
\hline
\textbf{Parameter} & \textbf{(*)} & \textbf{Description} \\
\hline
OBJECTIVE\_FUNCTION & * & Name of objective function \\

ZONE & * & ID of zone \\

BUDGET &   & Budget value \\

WIND\_DATA & * & ID of wind data \\

TI &   & Turbulence intensity (float value) \\

ELEVATION\_FUNCTION &   & ID of elevation function \\

WIND\_TURBINES & * & IDs of wind turbines (separated by commas) \\

SCALE\_FACTOR &   & Parameter by which to scale the zone (float value) \\

BLACKBOX\_OUTPUT & * & Order of the outputs of the blackbox (separated by commas).

Choices: OBJ, SPACING, PLACING, HEIGHT, BUDGET \\

OPT\_VARIABLES & * & Variables to optimize (separated by commas).  
Choices: COORDS, HEIGHTS, YAW, TYPES.  
Same order as point file. \\

NB\_WIND\_TURBINES & * & Integer value or VAR \\

CONSTRAINT\_FREE &   & TRUE or FALSE (default: FALSE) \\
\hline
\end{tabularx}

\caption{Parameter file fields and their descriptions. A star (*) indicates mandatory parameters}
\label{table:param_file_details}
\end{table}

\section{Wind data}
\label[appendix]{app:wind_data}

\begin{figure}[htbp]
\centering
\begin{subfigure}{0.35\textwidth}
\centering
\includegraphics[width=\linewidth]{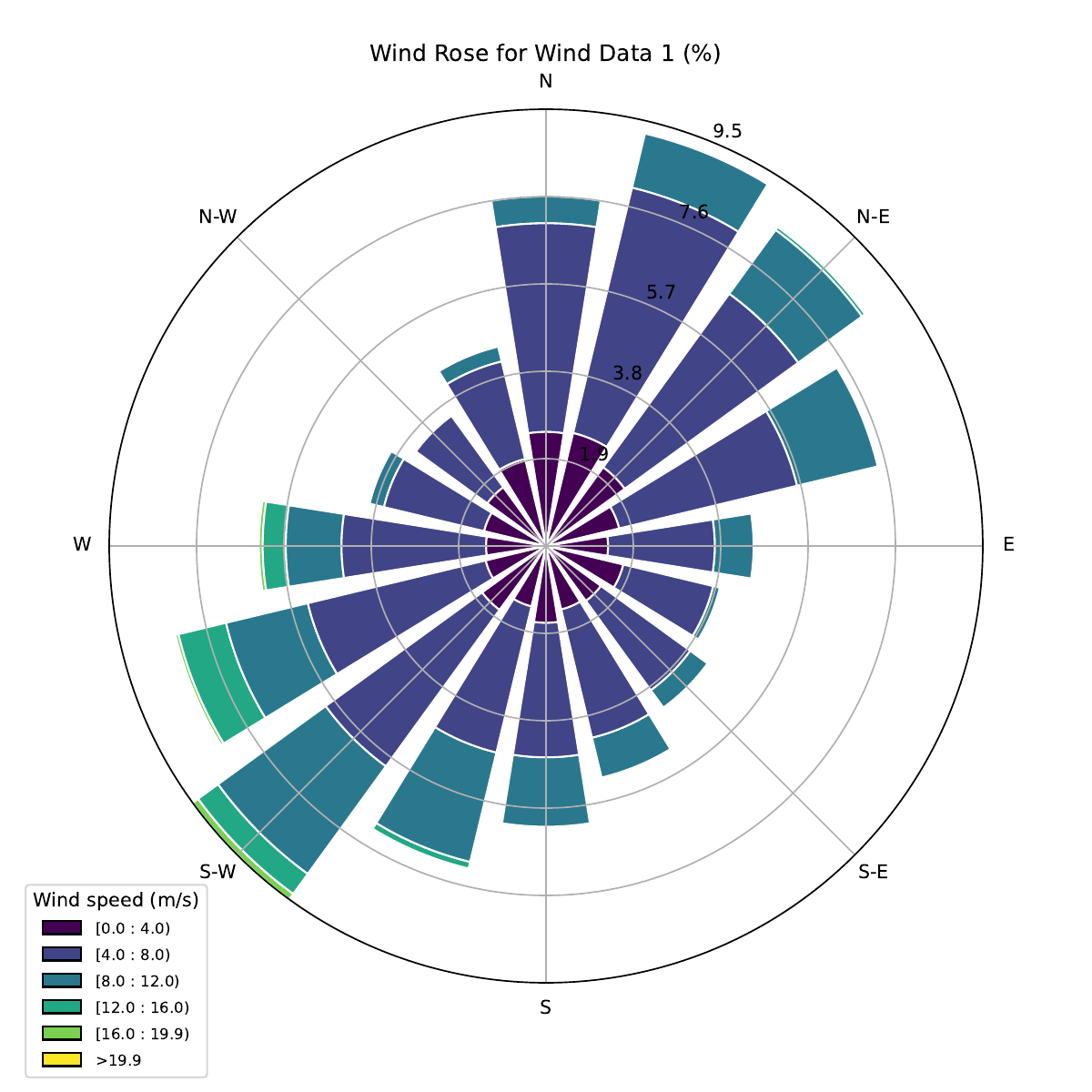}
\caption{Windrose~1}
\end{subfigure}
\hfill
\begin{subfigure}{0.35\textwidth}
\centering
\includegraphics[width=\linewidth]{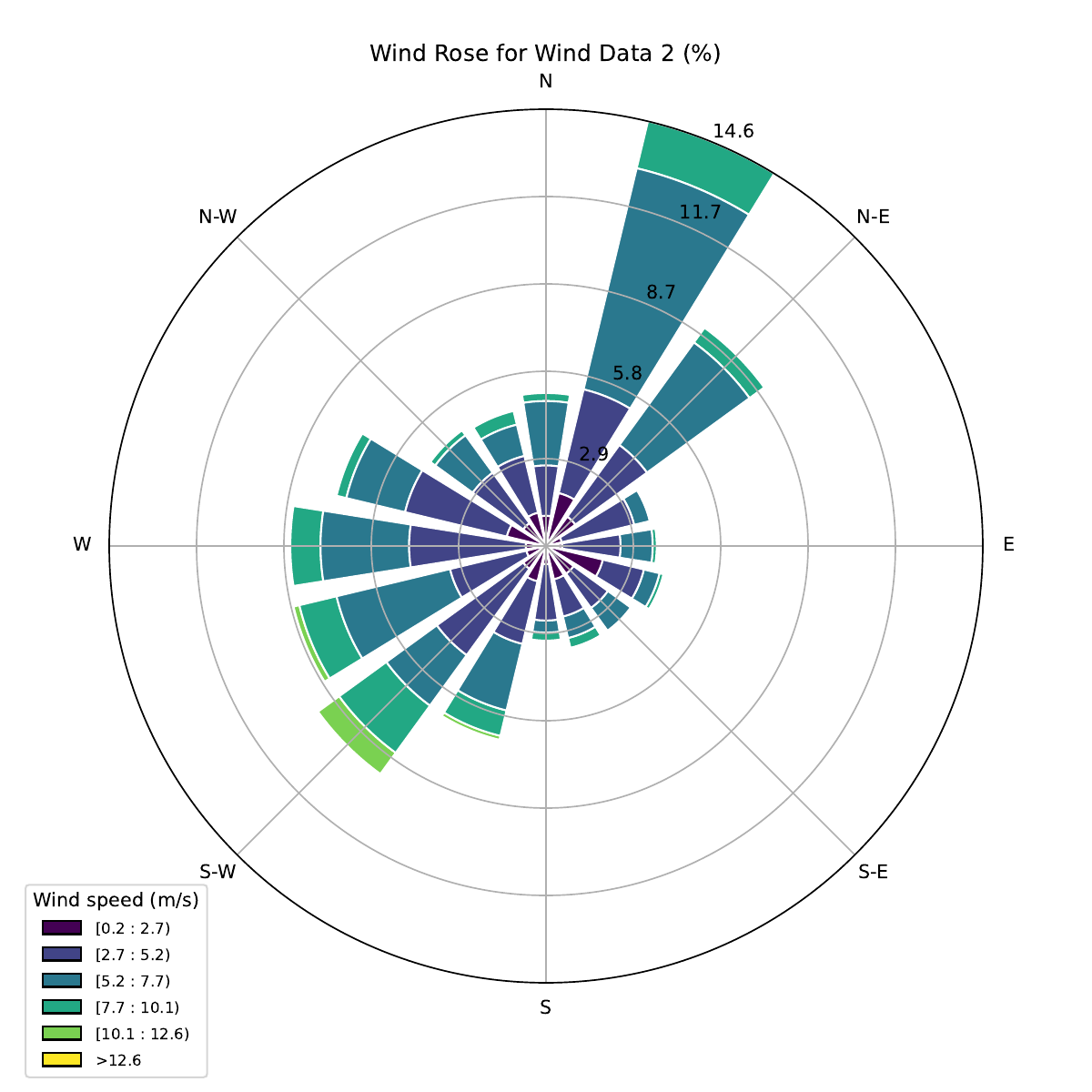}
\caption{Windrose~2}
\end{subfigure}
\vskip\baselineskip
\begin{subfigure}{0.35\textwidth}
\centering
\includegraphics[width=\linewidth]{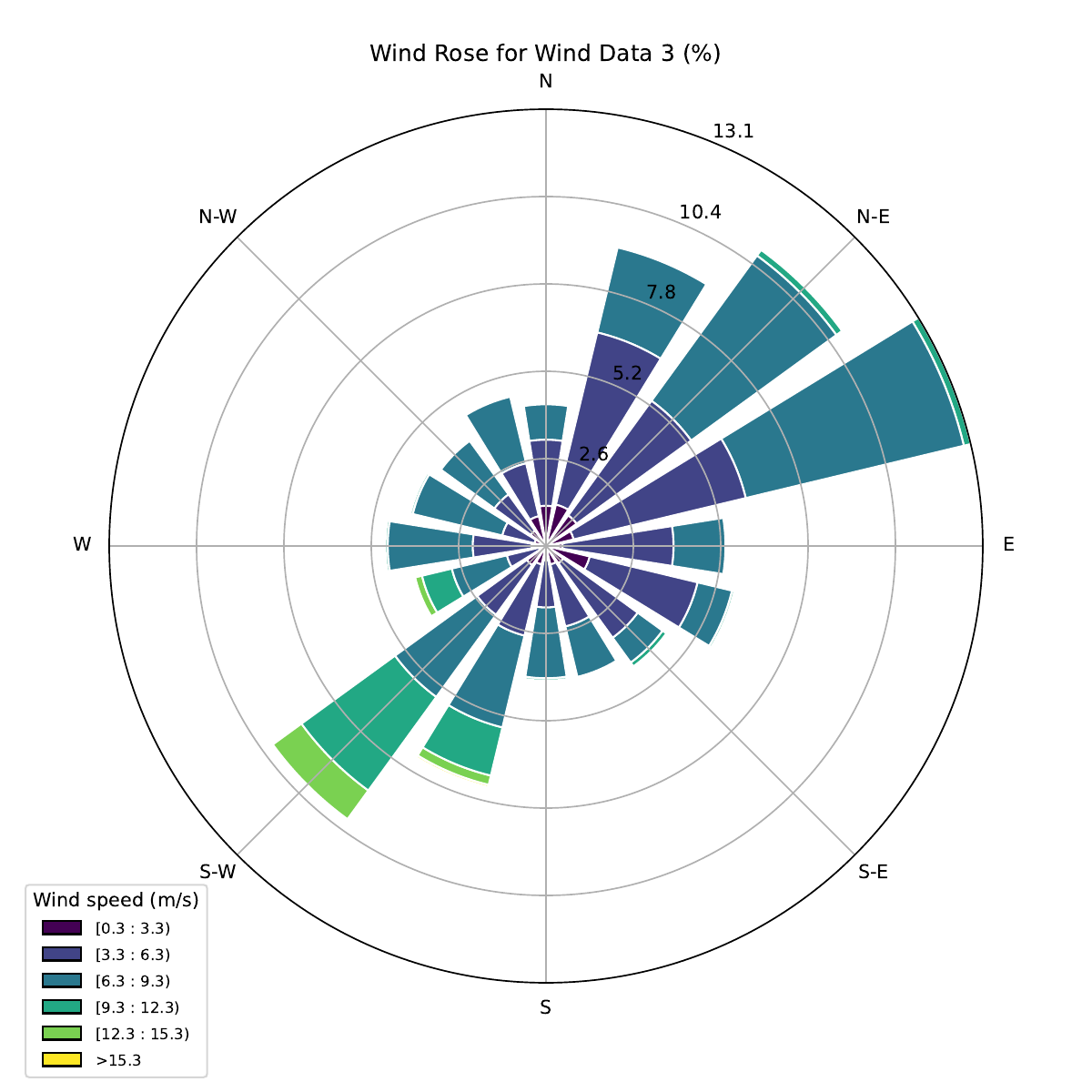}
\caption{Windrose~3}
\label{fig:available-wind-data-3}
\end{subfigure}
\hfill 
\begin{subfigure}{0.35\textwidth}
\centering
\includegraphics[width=\linewidth]{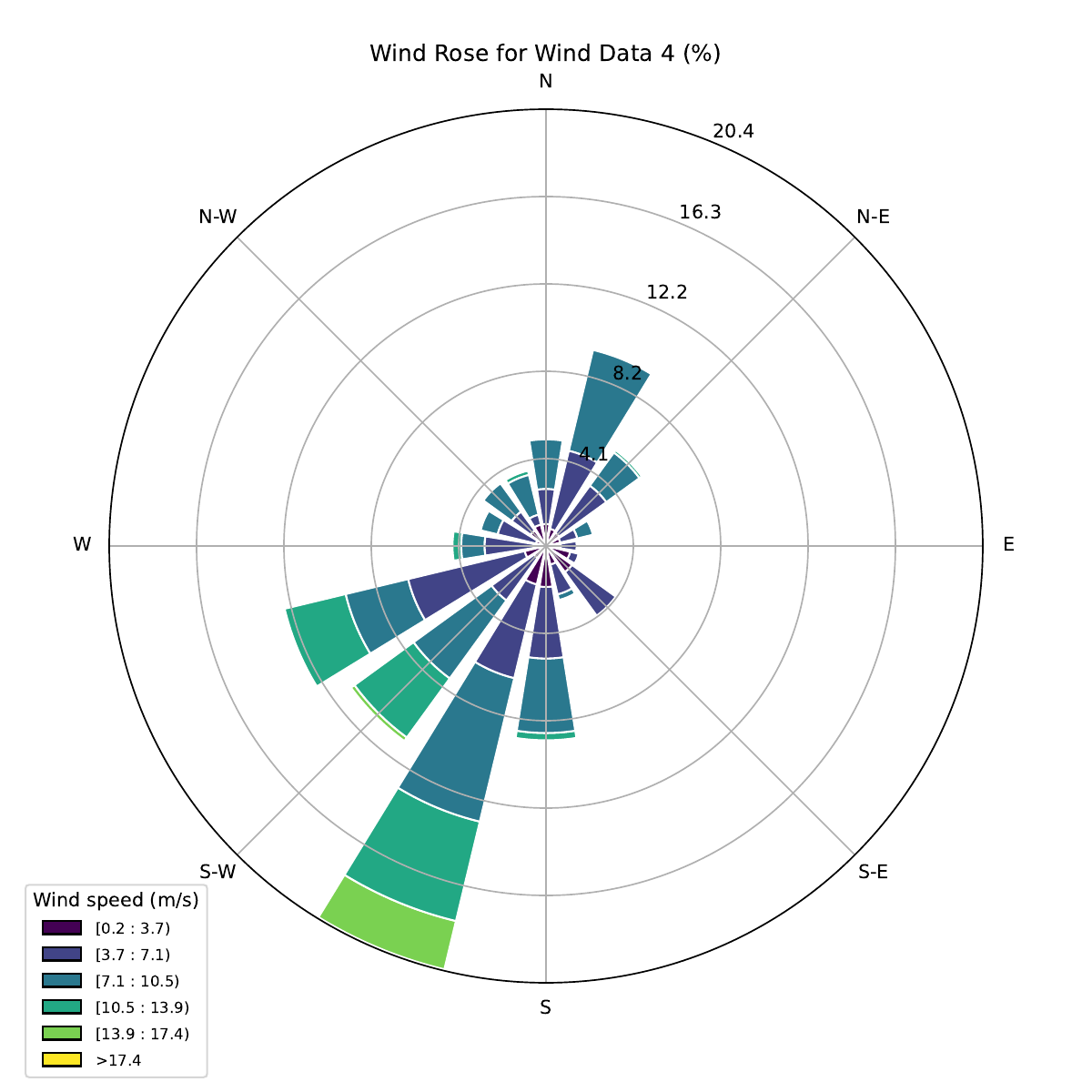}
\caption{Windrose~4}
\end{subfigure}
\caption{Available wind data}
\label{fig:available-wind-data}
\end{figure}

\section{Commands}
\label[appendix]{app:commands}

The \amon{} program is first and foremost a blackbox program, but it features many commands to help visualize points, data, and speed up computing time. The different commands are presented below. To see all commands, the help menu can be consulted with \texttt{amon -h}, and the help menu for a specific command can be consulted with \texttt{amon <command\_name> -h}.
The details are available in the \texttt{README.md} file~\citep{amongithub}.

\subsection{The \texttt{run} command}

This is the central command that runs the blackbox. It requires an instance number or a parameter file as well as a point to evaluate. It is also possible to set the seed, the fidelity, and the port used by the server if the server is used.
See \cref{section:server} for information about the server.

\subsection{The \texttt{show} commands}

\amon{} contains several zones, wind data sets, and turbine models, each of which can be visualized with the corresponding \texttt{show} command.
For example, the \texttt{show-zone} command displays the zone where the turbines are to be built, and can also plot the turbine locations given in a point file.
The \texttt{show-turbine} command displays the power curve and the thrust coefficient curve of a turbine model.

\subsection{The \texttt{check} and \texttt{instance-info} commands}
\label{section:check_instance-info}

The \texttt{check} command verifies that the outputs computed on the computer of the user are identical to reference outputs, which guarantees that results are reproducible across machines.

The \texttt{instance-info} command is used to see the details of an instance, such as what zone or wind data it uses, the turbine models available, etc. It is a quick way to get this information without going to the documentation.

\subsection{The \texttt{serve} and \texttt{shutdown} commands}
\label{section:server}

These two commands relate to the server mentioned in \cref{subsection:server-tests}.
Each call to \amon{} from the command line opens a new Python session, imports all the libraries, runs the simulation, and closes the session.
With large libraries such as \pywake, the import time becomes significant when the blackbox is called repeatedly.
Keeping a Python session active, as in a notebook, would avoid this cost, but would require solvers to implement a Python interface, whereas the command-line interface is simple and universal.
\amon{} therefore offers a server: a separate program keeps a Python session active, so that the libraries are imported only once, and waits for evaluation requests, while \amon{} is still called from the command line.
The server is started with the \texttt{amon serve} command, optionally with the \texttt{--port} flag to specify a port.
Then, in a separate terminal, the \texttt{run} command with the \texttt{-r} flag, and optionally the \texttt{--port} flag, sends requests to the server instead of computing in the current session.

\end{document}